\documentclass[reqno]{amsart}
\usepackage{amsmath, amsthm, amssymb, amstext}
\usepackage{hyperref,xcolor}
\hypersetup{pdfborder={0 0 0},colorlinks}
\usepackage[left=3cm,right=3cm,top=2.5cm,bottom=2.5cm]{geometry}
\usepackage{enumitem}
\allowdisplaybreaks
\usepackage{lineno}
\usepackage{graphicx}
\usepackage{caption}
\usepackage{mathtools}
\usepackage{tikz}
 \usepackage{lineno}
\usetikzlibrary{calc,arrows.meta}

\usetikzlibrary{arrows.meta}
\usepackage{caption}

\newtheorem{theorem}{Theorem}
\newtheorem{remark}[theorem]{Remark}
\newtheorem{lemma}[theorem]{Lemma}
\newtheorem{proposition}[theorem]{Proposition}

\newtheorem{definition}[theorem]{Definition}

\newcommand{\N}{\mathbb{N}}
\newcommand{\R}{\mathbb{R}}
\newcommand{\eps}{\varepsilon}
\newcommand{\ph}{\varphi}
\newcommand{\into}{\int_{\Omega}}
 
\newcommand{\inta}{\iint\limits_{\substack{x,y\in\R^N \\ \abs{x-y}\leq1}}} 
\newcommand{\intb}{\iint\limits_{\substack{x,y\in\R^N \\ \abs{x-y}\geq1}}}

\newcommand{\qform}{\mathcal{E}_{\logP}}

\newcommand{\logP}{\mathcal{L}_{p}}

\newcommand{\nX}{\|u\|_{\XO}}

\newcommand{\XO}{\mathbf{X_0^{p}}(\Omega)}
\newcommand{\nP}{\|u\|_{L^p(\Omega)}}
\renewcommand{\l}{\left}
\renewcommand{\r}{\right}
 
\def\abs#1{\left|{#1}\right|}

\usepackage{lineno}

\numberwithin{theorem}{section}
\numberwithin{equation}{section}

\renewcommand{\thetheorem}{\arabic{section}.\arabic{theorem}} 
\title[Singular problem]{Singular Dirichlet problems for the Logarithmic $p$-Laplacian}
\author[R. Arora]{Rakesh Arora} 
\address[R. Arora]{Department of Mathematical Sciences, Indian Institute of Technology Varanasi (IIT-BHU), Uttar Pradesh 221005, India}
\email{rakesh.mat@iitbhu.ac.in}

\author[A. Vaishnavi]{Arshi Vaishnavi} 
\address[A. Vaishnavi]{Department of Mathematical Sciences, Indian Institute of Technology Varanasi (IIT-BHU), Uttar Pradesh 221005, India}
\email{arshiv1998@gmail.com}


\begin{document}
\begin{abstract}
In this work, we study purely singular problems for the Logarithmic $p$-Laplacian with homogeneous Dirichlet boundary conditions. We first establish a new sufficient condition for the positivity of the first eigenvalue, extending the existing criterion based on the small domains to large thin domains. We then establish integrability estimates for weighted singular terms that rule out the \textit{Lazer-McKenna obstruction}. We show that positivity of the first eigenvalue is necessary for the existence of weak solutions and give a nonexistence result when the first eigenvalue is non-positive. When the first eigenvalue is positive, we prove the existence of a positive weak solution for every singular exponent. Finally, we prove uniqueness of weak solution under an additional mild assumption. These results are new even in the case $p=2.$
\end{abstract}
\maketitle
\tableofcontents
\section{Introduction}


The pioneering work of Crandall, Rabinowitz and Tartar \cite{Crandall-Rabinowitz-Tartar} laid the foundation for the systematic study of semilinear elliptic equations with singular nonlinearities and stimulated extensive research on the existence, uniqueness and qualitative properties of positive solutions. A prototypical problem in this context takes the form
\begin{equation}\label{prototype}
Lu=\frac{f(x)}{u^\gamma}
\quad \text{in }\Omega,
\qquad
u>0 \quad \text{in }\Omega,
\qquad
u=0 \quad \text{on }\partial\Omega,
\end{equation}
where $\Omega\subseteq\mathbb{R}^N$ is a bounded open set, $\gamma>0$ is the singular exponent and $f$ is a nonnegative given function. The solvability of this problem depends strongly on the interplay between the singular exponent, the integrability of the datum and its behaviour near the boundary. In particular, a fundamental distinction arises between the {\it weakly singular} regime $0<\gamma\leq1$ and the {\it strongly singular} regime $\gamma>1$. In the latter case, the singularity may prevent the solution from belonging to the natural energy space, motivating the consideration of weaker notions of solutions.

In \cite{Crandall-Rabinowitz-Tartar}, Crandall, Rabinowitz and Tartar considered \eqref{prototype} with
\[
L=-\Delta
\quad \text{and}\quad 
f\equiv 1,
\]
and established the existence and uniqueness of positive classical solutions for every $\gamma>0$. Their approach relies on regularizing the singular nonlinearity and applying the classical sub and supersolution method to the resulting nonsingular problems. Suitable comparison arguments provide uniform bounds for the approximating solutions and allow passage to the singular limit. 

A fundamental contribution to the finite energy solvability theory was subsequently made by Lazer and McKenna \cite{Lazer-McKenna}. They identified the critical role played by the singular exponent and established that a solution belongs to $H_0^1(\Omega)$ if and only if
$
0<\gamma<3.
$
The failure of finite energy solvability for $\gamma\geq3$ is commonly referred to as the \textit{Lazer-McKenna obstruction}. This result shows that the existence of positive solutions and their membership in the natural energy space are genuinely different issues.

The dependence of solvability on the integrability of the datum was further investigated by Boccardo and Orsina \cite{Boccardo-Orsina}. Considering problem \eqref{prototype} with \[L=-\Delta,   \quad f\in L^1(\Omega),\  f\geq0, \  f\not\equiv0\quad \text{and}  \quad\gamma>0,\] they established the existence of a distributional solution that is locally strictly positive in $\Omega$. They employed an approximation procedure in which the strong maximum principle ensures the local strict positivity of approximate solutions, thereby providing the necessary control over the singular term. More precisely, they obtained
\[
u\in W_0^{1,1}(\Omega) \quad \text{if} \ 0<\gamma <1, \qquad u\in H_0^1(\Omega) \quad \text{if} \ \gamma=1 \qquad \text{and} \ u\in H_{\mathrm{loc}}^1(\Omega), \quad \gamma>1.
\]
In the strongly singular case $\gamma>1$, the boundary condition is understood in a generalized sense, namely,
$
u^{\frac{\gamma+1}{2}}\in H_0^1(\Omega),
$
rather than through the usual Sobolev trace of $u$. Thus, their results provide an existence framework even when the solution does not belong to the natural energy space. We also recall that solutions with infinite energy may exist even for smooth data; see \cite{Lazer-McKenna}. The existence and uniqueness of finite energy solutions under stronger assumptions on the datum have also been investigated in \cite{Gi-Ma-Mu,Gi-Ma-Mu2,Ol-Pe}.


A further refinement of the finite-energy existence theory was obtained by Sun and Zhang \cite{Sun-Zhang} for the problem \eqref{prototype} with $f \in L^1(\Omega)$ and $f>0$ a.e. in $\Omega$. They established that the problem admits a unique solution in $H_0^1(\Omega)$ if and only if there exists $u_0\in H_0^1(\Omega)$ such that
\[
\int_\Omega f(x)|u_0|^{1-\gamma}\,dx<\infty.
\]
Moreover, they showed that
\[
\int_\Omega |u|^{1-\gamma}\,dx=\infty
\qquad
\text{for every }u\in H_0^1(\Omega),
\quad \gamma\geq3.
\]
Consequently, if $f$ is bounded away from zero, the above compatibility condition cannot hold for $\gamma\geq3$ and $f \not \equiv 0$, thereby recovering the \textit{Lazer-McKenna obstruction}. 
This emphasizes the importance of the interaction between the singularity and the boundary decay of the datum in determining finite energy solvability. For further contributions concerning local elliptic equations with singular nonlinearities, we refer to \cite{Gi-Ma-Mu, Gi-Ma-Mu2, Ghergu-Radulescu, Gui-Li, Ol-Pe, Radulescu, Sun-Wu-Long,Sun-Zhang} and the references therein.

On the other hand, Barrios, De Bonis, Medina and Peral \cite{Barrios}, investigated problem \eqref{prototype} with
\[
L=(-\Delta)^s,\ 0<s<1, \ N>2s\ \text{and} \ \gamma>0.
\]
In particular, by regularizing the singular nonlinearity and exploiting comparison principle,  they established the existence of very weak solution with
\[
u \in  H_0^s(\Omega) \qquad  \text{if} \ 0<\gamma<1 \ \text{and} \ f \in L^r(\Omega), \  r=\left(\frac{2_s^*}{1-\gamma}\right)', \
2_s^*=\frac{2N}{N-2s}.
\]
and 
\[
u^{\frac{1+\gamma}{2}}\in H_0^s(\Omega) \qquad \text{if} \ \gamma>1.
\]

Subsequently, Canino, Montoro, Sciunzi and Squassina \cite{Canino} extended these results to the nonlinear fractional $p$-Laplacian $(-\Delta)^s_p$, adapting the approximation and comparison techniques to the nonlinear nonlocal setting. A more detailed analysis of the problem \eqref{prototype} was carried out by Adimurthi, Giacomoni and Santra \cite{Adimurthi et al.} with 
\[
L=(-\Delta)^s, \quad f(x)\asymp\delta(x)^{-\beta},
\qquad 0\leq\beta<2s.
\]
Furthermore, the solution belongs to $H_0^s(\Omega)$ if $\gamma+\frac{\beta}{s}\leq 1$, whereas when $\gamma+\frac{\beta}{s}>1$, this membership holds if and only if
\begin{equation*}
2\beta+\gamma(2s-1)<1+2s.
\end{equation*}
This restriction on the singular exponent $\gamma$ can be regarded as the nonlocal analogue \textit{Lazer-McKenna obstruction}.
More recently, Arora, Nguyen and R\u{a}dulescu \cite{Arora-Nguyen-Radulescu} used Green kernel estimates to study existence, uniqueness and boundary behavior of positive weak solutions to purely singular equations and their variants with source or absorption terms. Their
framework covers a broad class of nonlocal operators, including the
restricted, censored and spectral fractional Laplacians. For further related works, we refer the reader to \cite{Arora-Radulescu, Biagi-Vechhi, Canino et al., Fiscella-Mishra, Mukherjee-Sreenadh, Mukherjee-Sreenadh1} and the references therein.

In recent years, considerable interest has been directed towards limiting nonlocal operators arising from the asymptotic behaviour of $(-\Delta_p)^s$ as $s\to0$. In particular, for $p=2$, Chen and Weth \cite{Chen-Weth} introduced the Logarithmic Laplacian, while Dyda, Jarohs and Sk \cite{Dyda-Jarohs-Sk} developed its nonlinear counterpart, the Logarithmic $p$-Laplacian. More precisely, the Logarithmic $p$-Laplacian $\logP$ can be formally interpreted as the derivative of the fractional $p$-Laplacian with respect to $s$ at $s=0$, namely
\[
\logP u(x)
=
\frac{d}{ds}\Big|_{s=0}
(-\Delta_p)^s u(x).
\]
where \[
(-\Delta_p)^s u(x)
=
C_{N,s,p}\,
\text{P.V.}
\int_{\R^N}
\frac{|u(x)-u(y)|^{p-2}(u(x)-u(y))}
{|x-y|^{N+sp}}
~dy,
\]
where $N\geq1$, $p\in(1,\infty)$, $s\in(0,1)$ and $C_{N,s,p}$ is a normalization constant.
For $u\in C_c^\theta(\R^N)$, for some $0<\theta \in\R$, it admits the integral representation
\[
\begin{split}
\logP u(x)
&=
C_{N,p}
\int_{\mathbb{B}_1(x)}
\frac{|u(x)-u(y)|^{p-2}(u(x)-u(y))}
{|x-y|^N}
~dy
\\
&\quad+
C_{N,p}
\int_{\R^N\setminus\mathbb{B}_1(x)}
\frac{|u(x)-u(y)|^{p-2}(u(x)-u(y))
-|u(x)|^{p-2}u(x)}
{|x-y|^N}
~dy
+
\rho_N|u(x)|^{p-2}u(x),
\end{split}
\]
where $x\in\R^N$, $\mathbb{B}_1(x)$ denotes the Euclidean ball of unit radius centred at $x$ and the constants $C_{N,p}$ and $\rho_N$ are defined below in \eqref{c-n,p}, \eqref{rho-N-def} respectively.

The study of equations driven by logarithmic-type operators has witnessed significant developments in recent years. Various aspects, including existence and uniqueness of solutions, eigenvalue problems, regularity theory and qualitative properties of solutions, have been investigated in \cite{AGV25, Arora-Giacomoni-Hajaiej-Vaishnavi, Arora-Hajaiej-Perera, Arora-Jarohs, Arora-Mukherjee, ATV26, Lara-Saldana, Chen-Veron, Jarohs-Saldana-Weth} and the references therein.

Despite these developments, singular equations involving the Logarithmic $p$-Laplacian remain unexplored. In particular, the existence, uniqueness and nonexistence theory for purely singular equations driven by this operator has not yet been understood. The present work aims to address this gap by developing a systematic theory for such problems. More precisely, we consider
\begin{align}
\label{main_problem-1}
\tag{$\mathcal{P}_f$}
\logP u
=
\frac{f(x)}{u^\gamma}
\quad \text{in } \Omega,
\qquad
u>0
\quad \text{in } \Omega,
\qquad
u=0
\quad \text{in } \R^N\setminus\Omega,
\end{align}
where $f:\Omega\to\R$ satisfies suitable integrability assumptions and $\gamma>0$.

A fundamental aspect of the solvability of \eqref{main_problem-1} is the sign of the first eigenvalue $\lambda^1_{\logP}$ (defined in \eqref{evp}) associated with the Logarithmic $p$-Laplacian. Indeed, the first eigenvalue is closely related to the validity of maximum principles for the operator (see \cite[Theorem 1.7]{Dyda-Jarohs-Sk}) and plays a decisive role in our existence/non-existence theory. One of the main conclusions of our analysis is that the positivity of $\lambda^1_{\logP}$ is necessary for the existence of positive solutions to \eqref{main_problem-1}. In particular, we establish nonexistence when $\lambda^1_{\logP}\leq0$ (see Theorem \ref{nonexist}). Thus, the positivity of the first eigenvalue emerges as a fundamental condition for the solvability of the purely singular problem.

This observation naturally raises the question of characterizing domains which leads to the positivity of $\lambda_{\logP}^1$. Several geometric criteria for this positivity are already available in the literature, including conditions involving the measure of the domain and its relative density in balls (see \cite{Dyda-Jarohs-Sk, Jarohs-Saldana-Weth}). In this work, we establish a new sufficient condition based on a logarithmic boundary Hardy inequality. Unlike the small-domain condition, our criterion does not require the measure of the domain to be small and can, in particular, ensure the positivity of the first eigenvalue for certain domains of arbitrarily large measure. Consequently, our result provides an additional geometric criterion for the positivity of $\lambda_{\logP}^1$ and hence for the validity of the corresponding maximum principles.

A further aspect of our analysis concerns the integrability of weighted
singular terms leading to the study of \textit{Lazer-McKenna obstruction} in our setting. In contrast to Laplacian and fractional Laplacian setting, we show that for every
$\gamma>0$ and $f\in L^1(\Omega)$, there exists $u\in\XO$ such that
\[
\int_\Omega f(x)|u|^{1-\gamma}\,dx<\infty.
\]
Thus, in the
Logarithmic $p$-Laplacian setting, no \textit{Lazer-McKenna obstruction} on the singular exponent arises. In particular, the corresponding
compatibility condition is fulfilled in the spirit of
Sun and Zhang \cite{Sun-Zhang}, thereby allowing finite energy
solutions even in strongly singular regimes.

Next, we turn to the solvability of \eqref{main_problem-1}. We first establish that positive solutions cannot exist unless $\lambda^1_{\logP}>0$, thereby identifying a necessary spectral condition for solvability. In particular, we prove nonexistence whenever $\lambda^1_{\logP}\leq0$. Conversely, when $\lambda^1_{\logP}>0$, we establish the existence of positive solutions for every singular exponent $\gamma>0$. 

Our approach to establishing existence of solutions is primarily variational and we seek solutions within the same functional framework for all $\gamma>0$.
For $0<\gamma\leq 1$, we employ the Nehari manifold method. When $0<\gamma<1$, we assume that the datum $f\in L^{\frac{p}{p+\gamma-1}}(\Omega)$. This integrability requirement is consistent with the limiting case $s\to0$
of the corresponding condition in the fractional setting considered in \cite{Canino}. For $\gamma=1$, the natural functional framework is an Orlicz space $L^\vartheta(\Omega)$
associated with a weak $\Phi$-function $\vartheta$ of growth $\vartheta(t) \sim t \ln t$ for large $t$. Moreover, for $\gamma>1$, the standard Nehari manifold is not closed, which prevents a direct application of the usual minimization
argument. To overcome this difficulty, we introduce a modified
constraint set, inspired by the approach in \cite{Sun-Zhang} and establish the existence of a solution
under the assumption $f\in L^1(\Omega)$, the natural endpoint
within the Lebesgue scale.

Thus, our existence theory covers both the weakly singular regime $(0<\gamma\leq1)$ and the strongly singular regime $(\gamma>1)$ within the same general framework. Moreover, we obtain uniqueness of positive solutions under the additional assumption that the Logarithmic $p$-Laplacian satisfies a comparison principle. These results provide a comprehensive description of the solvability of the purely singular problem in terms of the first eigenvalue and the validity of the comparison principle.

The paper is organized as follows. In Section \ref{sec:main-res}, we introduce the functional-analytic framework for Dirichlet problems associated with the Logarithmic $p$-Laplacian, state our main results and discuss the principal difficulties involved in their proofs. Section \ref{sec:positivitycriterion} is devoted to establishing a new sufficient condition for the positivity of the first eigenvalue associated with the Logarithmic $p$-Laplacian. In this section, we also give an example illustrating the absence of \textit{Lazer-McKenna obstruction}. 
In Section \ref{sec:pure-singular}, we investigate the purely singular problem \eqref{main_problem-1}. We establish nonexistence when the first eigenvalue is non-positive, prove existence for all singular exponents when it is positive and obtain uniqueness under the additional assumption of a comparison principle. Finally, Appendix \ref{appendix} collects relevant results from the literature, together with some preliminary results that will be used throughout the paper.

\section{Function spaces and Main results}\label{sec:main-res}

In this section, we introduce the variational framework associated with the Logarithmic $p$-Laplacian and formulate the notion of weak solutions to the Dirichlet problem \eqref{main_problem-1}. We then state the main results of this work and discuss the principal analytical difficulties involved in their proofs.

Let $N\in\N$, $p\in(1,\infty)$ and let $\Omega\subseteq\R^N$ be a bounded open set with Lipschitz boundary. We denote by $\|\cdot\|_{L^a(\Omega)}$ the standard norm in $L^a(\Omega)$, given by
\[
\|u\|_{L^a(\Omega)}
:=
\left(\into  |u|^a~dx\right)^{\frac{1}{a}}
\quad \text{for } 1\leq a<\infty,
\qquad
\|u\|_{L^\infty(\Omega)}
:=
\text{ess\,sup}_\Omega |u|.
\]
The natural energy space for problem \eqref{main_problem-1} is defined by
\[
\XO:=
\left\{
u\in L^p(\Omega):
[u]_{\XO}<\infty
\ \text{and}\
u=0\ \text{in}\ \R^N\setminus\Omega
\right\},
\]
where
\begin{equation}\label{c-n,p}
[u]_{\XO}^p
:=
C_{N,p}\inta
\frac{|u(x)-u(y)|^p}{|x-y|^N}~dx~dy,
\qquad
C_{N,p}:=
\frac{p\Gamma\l(\frac{N}{2}\r)}
{2\pi^{\frac{N}{2}}},
\end{equation}
and $\Gamma$ denotes the Gamma function. We equip $\XO$ with the norm
\[
\nX
=
\l(\nP^p+[u]_{\XO}^p\r)^{\frac{1}{p}}.
\]
With this norm, $\XO$ is a reflexive Banach space (see \cite[Section 3]{Foghem}). Moreover, it follows from \cite[Proposition 4.1]{Dyda-Jarohs-Sk} that $[\cdot]_{\XO}$ defines an equivalent norm on $\XO$.

Let
\[
h(t):=|t|^{p-2}t
\quad \text{for every } t\in\R.
\]
The nonlinear form associated with the Logarithmic $p$-Laplacian is denoted by $\qform(\cdot,\cdot)$ and is defined as
\begin{equation*}
\qform(u,v)
=
\mathcal{E}_p(u,v)
+
\mathcal{F}_p(u,v)
+
\rho_N\int_{\R^N}h(u(x))v(x)~dx,
\end{equation*}
where
\begin{equation}\label{rho-N-def}
\rho_N=\rho_N(p)
:=
2\ln 2-\gamma+\frac{p}{2}\psi\left(\frac{N}{2}\right),
\qquad
\psi:=\Gamma'/\Gamma,
\qquad
\gamma:=-\Gamma'(1),
\end{equation}
and
\[
\mathcal{E}_p(u,v)
:=
\frac{C_{N,p}}{2}\inta
\frac{h(u(x)-u(y))(v(x)-v(y))}
{|x-y|^N}~dx~dy,
\]
\begin{equation*}
\begin{split}
\mathcal{F}_p(u,v)
:=
\frac{C_{N,p}}{2}\intb
\frac{\Upsilon(u(x),u(y),v(x),v(y))}
{|x-y|^N}~dx~dy,
\end{split}
\end{equation*}
with $\Upsilon:\R^4\to\R$ given by
\[
\Upsilon(z_1,z_2,t_1,t_2)
=
h(z_1-z_2)(t_1-t_2)
-h(z_1)t_1-h(z_2)t_2.
\]
Next, we recall the definitions of $\Phi$-function and Orlicz spaces.
\begin{definition}
	Let  $\ph \colon (0,+\infty) \to \R$ be a function and $p,q>0$. We say that
	\begin{enumerate}
		\item[\textnormal{(i)}]
			$\ph$ is almost increasing , if there exists $a \geq 1$ such that $\ph(s) \leq a \ph(t)$ for all $0 < s < t$.
		\item[\textnormal{(ii)}]
			$\ph$ is almost decreasing, if there exists $a \geq 1$ such that $a \ph(s) \geq \ph(t)$ for all $0 < s < t$.
	\end{enumerate}
We say that $\ph$ satisfies the property \textnormal{(aInc)}$_p$
			if $\frac{\ph(t)}{t^p}$ is almost increasing and \textnormal{(aDec)}$_q$ if $\frac{\ph(t)}{t^q}$ is almost decreasing.
\end{definition}
\begin{definition}
	A function $\ph \colon [0,+\infty) \to [0,+\infty]$ is said to be a $\Phi$-function, if $\ph$ is increasing and satisfies 
    \[
    \ph(0)=0, \quad \lim_{t\to 0^+} \ph(t) = 0 \quad \text{and} \quad \lim_{t \to +\infty} \ph(t) = +\infty.
    \]
Moreover, $\ph$ is said to be a convex $\Phi$-function (denoted by $\ph \in \Phi_c$) if $\ph$ is left-continuous, convex and it is said to be a weak $\Phi$-function (denoted by $\ph \in \Phi_w$) if $\ph$ satisfies \textnormal{(aInc)}$_1$ on $(0,\infty)$.
    \end{definition}   
Denote by $M(\Omega)$, the set of all real-valued Lebesgue measurable functions defined on $\Omega.$
Let $\vartheta \colon [0,+\infty) \to [0,+\infty]$ be a convex $\Phi$-function. Then, the modular function associated with $\vartheta$ is defined as
	\begin{align*}
		\varrho_\vartheta (u) := \into \vartheta(\abs{u(x)}) ~dx \quad \text{for every} \ u \in M(\Omega).
	\end{align*}
	The set
	\begin{align*}
		L^\vartheta (\Omega) := \{ u \in M(\Omega)\,:\, \varrho_\vartheta(  u) < \infty \text{ for some }   > 0 \}
	\end{align*}
	equipped with the Luxemburg norm
	\[
		\|u\|_\vartheta = \inf \bigg\{ \lambda  > 0 \,:\, \varrho_\vartheta \l( \frac{u}{\lambda } \r)  \leq 1 \bigg\}
\]
is a Banach space (see \cite[Theorem 3.3.7]{Harjulehto-Hasto}).
Let $\zeta : [0,\infty) \to [0,\infty]$. We denote by $\zeta^\ast$, the Young conjugate function 
of $\zeta$, which is defined as
\begin{equation}\label{young-conj}
\zeta^\ast(s) := \sup_{t \geq 0} \{ ts - \zeta(t) \} \quad \text{for} \ s \geq 0.
\end{equation}
We now recall the continuous embedding into Orlicz-type spaces established recently in \cite{Arora-Giacomoni-Hajaiej-Vaishnavi} .
\begin{theorem}\label{thm:embd:results}
Let $\Omega\subseteq \R^N$ be a bounded domain and $\sigma:[0,\infty) \to [0,\infty)$ be a convex $\Phi$-function such that $\sigma(t):= t^p \ln(e+t)$ for all $t \geq 0$.
Then, the embedding $\XO \hookrightarrow L^\sigma(\Omega)$ is continuous.
\end{theorem}

Next, we introduce the notion of weak solution to the problem \eqref{main_problem-1}.

\begin{definition}
\label{weak-sol-def-puresing}
A function $u\in\XO$ is called a weak solution to the problem \eqref{main_problem-1} if
\[
u>0 \ \text{a.e. in }\Omega,
\qquad
fu^{-\gamma}\ph\in L^1(\Omega),
\]
and
\[
\qform(u,\ph)
=
\into  \frac{f(x)}{u^\gamma}\ph~dx
\quad \text{for every } \ph\in \XO.
\]
\end{definition}
We now present the main results of this work. We begin with a new sufficient condition for the positivity of the first eigenvalue associated with the Logarithmic $p$-Laplacian. 

\begin{theorem}
\label{thm-positiveeigenv}
Let $\Omega\subseteq\R^N$ be a bounded Lipschitz domain. For $x\in\Omega$, let $\delta(x):=\text{dist}(x,\partial\Omega).$ Let $\alpha>0$ and suppose that
\begin{equation}\label{assump}\tag{$\delta_\Omega$}
\delta(x)\leq
e^
{\frac{-2 \left(\alpha+d_{1} |\Omega| + d_{2}\right)
\mathsf{c_{p,\text{N}}}}{C_{N,p}}}
\quad\text{for a.e. }x\in\Omega,
\end{equation}
where $\mathsf{c_{p,\text{N}}}$ and $d_i$, $i=1,2$ are defined in \eqref{hardy-inequ}, \eqref{dp,n} respectively.
Then,
$
\lambda^1_{\logP}>0.
$
\end{theorem}

\begin{remark}
The condition \eqref{assump} implies
\[
|\Omega|\leq
\frac{C_{N,p}}{2d_1c_{p,N}}
\log\left(
\frac{1}{\sup\limits_{x\in\Omega}\delta(x)}
\right)
-\frac{\alpha+d_2}{d_1}.
\]
This establishes a logarithmic relationship between the
measure of the domain and the maximal distance of its
points from the boundary. In particular, a smaller value
of $\sup_{x\in\Omega}\delta(x)$ permits a larger value of
$|\Omega|$. Hence, condition \eqref{assump} does not necessarily restrict the measure of the domain to be small; domains with arbitrarily large measure can be accommodated, provided their distance function satisfies the prescribed bound.
\end{remark}

The next result concerns the integrability of weighted singular terms leading to the absence of \textit{Lazer-McKenna obstruction} in our setting.
\begin{proposition}
\label{integrability-example}
Let $\Omega\subseteq \R^N$ be a bounded Lipschitz domain, $\gamma >0$ and $ f \in L^{m_\ast}(\Omega)$ where $m_\ast:= \max\{1,\frac{p}{p+\gamma-1}\}$. Then, there exists a function $u\in\XO$ such that
\begin{equation}\label{compati-cond}
    \into  f(x)|u|^{1-\gamma}~dx<\infty.
\end{equation}
\end{proposition}
The membership of a function in $\XO$ does not automatically guarantee the integrability of $u^{1-\gamma}$ when $\gamma>1$. This difficulty is particularly relevant in the strongly singular regime, where the weighted singular term plays a crucial role in the variational formulation. We overcome this issue by proving through an example that, for every $\gamma>0$ and $f\in L^1(\Omega)$, there exists a function $u$ in $\XO$ for which \eqref{compati-cond} holds.

We next turn to the existence and nonexistence theory for the purely singular problem \eqref{main_problem-1}. Our first result establishes that the positivity of the first eigenvalue is a necessary condition for the existence of positive solutions.

\begin{theorem}
\label{nonexist}
Let $\Omega\subseteq\R^N$ be a bounded open set, $\gamma>0$ and let $f>0$ a.e. in $\Omega$. If $\lambda_{\logP}^1\leq0$, then there does not exist a solution to the problem \eqref{main_problem-1} in the sense of Definition \ref{weak-sol-def-puresing}.
\end{theorem}

Having established the necessity of the positivity of the first eigenvalue for the existence of positive solutions, we now show that this condition is also sufficient for the same, under suitable assumptions on the datum $f$. 

\begin{theorem}
\label{exist<1}
Let $\Omega\subseteq\R^N$ be a bounded open set, $\lambda^1_{\logP}>0$, $0< \gamma <1$, 
\[
f\in L^m(\Omega),
\qquad
m:=\frac{p}{p+\gamma-1} \qquad \text{and} \qquad f>0 \ \text{a.e. in }\Omega.
\]
Then, the problem \eqref{main_problem-1} admits at least one solution in the sense of Definition \ref{weak-sol-def-puresing}.
\end{theorem}

\begin{theorem}
\label{exist=1}
Let $\Omega\subseteq\R^N$ be a bounded open set, $\lambda^1_{\logP}>0$ and $\gamma>1$. Let $\vartheta:[0,\infty)\to[0,\infty)$ be a weak $\Phi$-function such that \begin{equation}
    \label{theta-limit}
    \lim_{t\to\infty} \frac{\vartheta(t)}{t\ln t}=\ell > 1.
\end{equation} 
Let $f\in L^{\vartheta}(\Omega)$ and $f>0$ a.e. in $\Omega.$ Then, the problem \eqref{main_problem-1} admits at least one solution.
\end{theorem}

\begin{theorem}
\label{exist>1}
Let $\Omega\subseteq\R^N$ be a bounded open set, $\lambda^1_{\logP}>0$, $\gamma>1$ and $f\in L^1(\Omega)$ such that $f > 0$ a.e. in $\Omega$. 
Then, the problem \eqref{main_problem-1} admits at least one solution.
\end{theorem}

We now discuss the main difficulties associated with the analysis of the problem \eqref{main_problem-1} and the strategies adopted to overcome them.
A fundamental difficulty is that the nonlinear form associated with the Logarithmic $p$-Laplacian can take both positive and negative values, which complicates the establishment of a comparison principle. Moreover, positivity of the first eigenvalue can fail on domains of sufficiently large measure. The approximation methods commonly used in literature (see \cite{Arora-Nguyen-Radulescu, Arora-Radulescu, Barrios, Canino, Mukherjee-Sreenadh, Mukherjee-Sreenadh1}) to establish existence for weakly singular problems rely on both properties and are therefore unsuitable for our setting. To overcome this difficulty, we employ the Nehari manifold method, which provides a suitable variational approach for establishing the existence of positive solutions. The proof establishes the fibering map properties to locate a critical point on the Nehari manifold, proves boundedness and compactness of a minimizing sequence despite the singular nonlinearity and verifies that the minimizer of energy is a critical point yielding a positive solution. The borderline case $\gamma=1$ poses an additional difficulty for the
variational approach. The singular term gives rise to a weighted
logarithmic contribution to the energy, which can diverge when $|u|$
approaches zero. We therefore supplement the Nehari constraint with
the condition $f\ln|u|\in L^1(\Omega)$ to ensure that the energy is finite on the Nehari set. Establishing a lower bound for the energy on this set then requires a uniform estimate for the positive part of $f\ln|u|$.

The strongly singular case $(\gamma>1)$ presents new additional challenges. For singular problems involving the local and fractional $p$-Laplacian, the analysis in this regime often relies on suitable nonlinear transformations of the solution, together with delicate boundary regularity estimates (see, for example, \cite{Arora-Nguyen-Radulescu, Arora-Radulescu, Barrios}). However, a comparable regularity theory is not presently available for the Logarithmic $p$-Laplacian. Furthermore, when $\gamma>1$, the singular term in the associated energy functional prevents the functional from being continuous on the entire space $\XO$. Consequently, the corresponding Nehari manifold need not be closed, making the standard Nehari manifold approach inadequate. We overcome this difficulty by employing a modified Nehari manifold framework, which enables us to establish the existence of solutions in the strongly singular regime without relying on the aforementioned transformations or boundary regularity estimates. The idea is to prove existence of a positive weak solution to the problem \eqref{main_problem-1} by minimizing the associated energy functional over the constraint set \[\mathcal{M}:=\left\{
u\in \XO\setminus\{0\}: \, 
\qform(u,u)
-
\into f(x)|u|^{1-\gamma}~dx
\geq 0
\right\}\]
which is non-empty due to Proposition \ref{integrability-example}. Applying Ekeland's variational principle yields a minimizing sequence converging to a limit in $\XO$ that belongs to the Nehari manifold $\mathcal{N}_\gamma$ which contains all nontrivial weak solutions of \eqref{main_problem-1}.

A further important issue concerns the positivity of the obtained solutions. Because the associated nonlinear form changes sign, standard positivity arguments require care; notably, we avoid relying on a comparison principle. Instead, we exploit the integrability of the weighted singular terms to establish that the solutions are positive almost everywhere in $\Omega$.

Finally, we investigate the uniqueness of positive solutions. More precisely, we show that the condition $h_\Omega(x)+\rho_N\geq 0$ for every $x\in\Omega$ guarantees the comparison principle for the Logarithmic $p$-Laplacian and consequently yields the following result on uniqueness of positive solutions. 

\begin{theorem}
\label{uniqueness}
Let $\Omega\subseteq\R^N$ be a bounded open set and $h_\Omega(x)+\rho_N \geq 0$ for every $x\in\Omega$, where $h_\Omega$ and $\rho_N$ are defined in \eqref{h-def} and \eqref{rho-N-def}, respectively. Then, the problem \eqref{main_problem-1} admits at most one weak solution in the sense of Definition~\ref{weak-sol-def-puresing}.
\end{theorem}

\begin{remark}
We also establish uniqueness of solutions for $p = 2$ without imposing the condition $h_{\Omega}(x) + \rho_N \geq 0$ for every $x\in\Omega$, by exploiting the linearity of the operator and the bilinear structure of $\mathcal{E}_{\mathcal{L}_2}(\cdot,\cdot)$, whereas uniqueness for $p \neq 2$ without the assumption $h_\Omega(x)+\rho
_N\geq 0$ remains open.
\end{remark}

\section{Positivity of the first eigenvalue and absence of Lazer-McKenna obstruction} 
\label{sec:positivitycriterion}
The validity of the maximum principle for the Logarithmic
$p$-Laplacian is closely related to the positivity of its first
eigenvalue. We therefore investigate sufficient conditions under
which this eigenvalue is strictly positive. In particular, we are
interested in conditions that do not require the measure of the
underlying domain to be small.

We first recall the variational characterization of the first eigenvalue and its connection with the maximum principle. We then review known positivity criterion available in the literature. Our main result is a different sufficient condition, obtained
by means of a logarithmic boundary Hardy inequality. This condition depends on the distance of points in the domain to its boundary and, as we shall see, can apply even to domains of arbitrarily large measure.

\begin{theorem}
\cite[Theorem 7.2]{Dyda-Jarohs-Sk}
Let $\Omega$ be a bounded open set in $\R^N$ and $p\in(1,\infty)$. Consider the following minimization problem
\begin{equation}
 \lambda_{\logP}^1
=
\inf\left\{
\qform(u,u): u\in \XO
\text{ and }
\|u\|_{L^p(\Omega)}=1
\right\}.
\label{evp}
\end{equation}
Then, the quantity $ \lambda_{\logP}^1$ is the first eigenvalue and the extremal function $\zeta_1$ of \eqref{evp} is the first eigenfunction of
\[
\begin{cases}
\logP u=  \lambda |u|^{p-2}u & \text{in } \Omega,\\
u=0 & \text{in } \R^N\setminus\Omega,
\end{cases}
\]
corresponding to $ \lambda_{\logP}^1$, it is strictly positive and is bounded.

\end{theorem}

\subsection{Maximum principle} We first recall the connection between the positivity of the first
eigenvalue and the maximum principle.
\begin{theorem}\cite[Theorem 7.5]{Dyda-Jarohs-Sk}
  Let $\Omega \subseteq \mathbb{R}^N$ be an open bounded set. 
Then, the operator $\logP$ satisfies the maximum principle in $\Omega$ 
if and only if $\lambda^1_{\logP} > 0$.  
\end{theorem}

In fact, positivity of the first eigenvalue also yields the following
strong maximum principle.
\begin{theorem}\cite[Theorem 1.7]{Dyda-Jarohs-Sk}
Let $\Omega \subseteq \R^N$ be an open bounded set. If and only if
$
\lambda_{\logP}^1>0
$
holds, the following is true: For any $u \in \XO$ satisfying weakly
\[
\logP u \geq 0 \quad \text{in } \Omega,
\qquad
u=0 \quad \text{in } \R^N \setminus \Omega,
\]
it follows that either $u \equiv 0$ in $\Omega$ or $u>0$ in $\Omega$ in the sense that
$
\text{ess\,inf}_{K} u >0
$
for all compact sets $K \subseteq \Omega$.
\end{theorem}
Thus, obtaining sufficient conditions for the positivity of
$\lambda_{\logP}^1$ is also important for establishing
maximum principles for $\logP$.
 
\subsection{Known sufficient conditions for positivity}
We begin by recalling some previously known sufficient conditions for the positivity of $\lambda^1_{\logP}$. These conditions are formulated in terms of geometric properties of the domain, such as its measure and its relative density in balls.

\medskip
\noindent\textbf{1.) Criterion based on small domains:}
The following estimate provides a lower bound for the first eigenvalue in terms of the measure of $\Omega$.

\begin{lemma}\cite[Lemma 7.7]{Dyda-Jarohs-Sk} 
 For $\Omega\subseteq\R^N$ open and bounded, it holds
\[
\frac{p}{N}\ln\frac{|\mathbb B_1|}{|\Omega|}
+\rho_N
\leq
\lambda^1_{\logP}
\leq
\frac{1}{|\Omega|}
\into  h_\Omega(x)~dx
+\rho_N
\]
 where
\begin{equation}\label{h-def}
h_\Omega(x)
:=
C_{N,p}
\left(
\int_{\mathbb B_1(x)\setminus\Omega}
\frac{dy}{|x-y|^N}
-
\int_{\Omega\setminus \mathbb B_1(x)}
\frac{dy}{|x-y|^N}
\right),
\end{equation}
Moreover, if
$
h_\Omega(x)+\rho_N \geq 0
\ \text{in }\Omega$, $h_\Omega + \rho_N \not \equiv 0$ then $\lambda_{\logP}^1>0.$
\end{lemma}

 \begin{remark}\label{rem:measureomega}In particular, the above lemma implies,
$\lambda^1_{\logP}>0$ if $|\Omega|$ is small enough, {\it i.e.,} $\lambda^1_{\logP}>0$ if
\begin{equation}\label{assump1}\tag{$h_\Omega$}
|\Omega|<|\mathbb B_1|e^{\frac{N\rho_N}{p}}=:V^\ast.
\end{equation}
\end{remark}
Notice that
the condition \eqref{assump1} depends only on the measure of the domain and does not take its geometric shape into account.\\
\medskip
\noindent\textbf{2.) Criterion based on relative density:}
A geometric criterion ensuring the lower bound of the function $h_\Omega(\cdot)$ is given by Jarohs, Salda\~na and Weth in \cite[(1.17)]{Jarohs-Saldana-Weth}. 
For $r>0$, define the relative $r$-density of the
set $\Omega \subseteq \mathbb{R}^N$ by
\[
d_r(\Omega):=\sup_{x\in\Omega}\frac{|\mathbb B_r(x)\cap\Omega|}{|\mathbb B_r|}.
\]
For any open and bounded $\Omega \subseteq \mathbb{R}^N$ and every $r > 0$,  they established that
\[
h_0(\Omega)=\inf\limits_{x\in\Omega}h_\Omega(x) \geq
-\frac{2}{N}\ln\left[
d_r(\Omega)
\left(
\frac{|\Omega|}{|\mathbb B_1|}
+r^N(1-d_r(\Omega))
\right)
\right].
\]
Consequently, recalling that $h_\Omega(x)+\rho_N \geq 0$ in $\Omega$ is a sufficient condition in \cite[Lemma 7.7]{Dyda-Jarohs-Sk} for the positivity of the first eigenvalue, we obtain that
\begin{equation}\label{rel-dens}
d_r(\Omega)
\left(
\frac{|\Omega|}{|\mathbb B_1|}
+r^N(1-d_r(\Omega))
\right)
< e^{\frac{N\rho_N}{2}}
\end{equation}
for some $r>0$ is sufficient to ensure
$
\lambda_{\mathcal{L}_2}^1>0.
$

\subsection{A new sufficient condition based on logarithmic boundary Hardy inequality}

We now establish another sufficient condition for the positivity of the first eigenvalue. Unlike the preceding criterion \eqref{assump1}, the condition obtained below is based on the distance to the boundary and does not require the measure of the domain to be small. We assume that $\Omega\subseteq\mathbb R^N$ is a bounded Lipschitz domain and denote
\[
\delta(x)=\text{dist}(x,\partial\Omega),
\ x\in\Omega.
\]
The main ingredient is the following logarithmic boundary Hardy inequality
proved in \cite[Theorem 1.2]{Dyda-Jarohs-Sk}: there exists a constant $\mathsf c_{p,N}>0$ such that for every $u \in L^p(\Omega)$,
\begin{equation}
\label{hardy-inequ}
\into  |u(x)|^p
\ln^+\left(\frac{1}{\delta(x)}\right)~dx
\leq
\mathsf c_{p,N} \left(
\iint_{\substack{\Omega \times \Omega\\ |x-y|<1}}
\frac{|u(x)-u(y)|^p}{|x-y|^N}~dy~dx
+
\into  |u(x)|^p~dx
\right).
\end{equation}

For convenience, we set
\begin{equation}\label{dp,n}
\mathsf d_{p,N}
:=  d_1 |\Omega| + d_2,  
\end{equation}
where 
\[
d_1:= C_{N,p} \max\left\{
2(p-1),\,3^{p-1}+2^{p-1}
\right\} >0 \quad \text{and} \quad d_2:= \frac{C_{N,p}}{2} - \min\{\rho_N,0\}>0.
\]

\medskip
\noindent \textbf{\textit{Proof of Theorem \ref{thm-positiveeigenv}:}}
Using \eqref{hardy-inequ} and by the definition of
$\mathcal{E}_p(\cdot,\cdot)$, we get
\begin{equation}\label{estimate-1}
\begin{split}
&\frac{C_{N,p}}{2\mathsf{c_{p,\text{N}}}}
\into  |u(x)|^p
\ln^+\left(\frac{1}{\delta(x)}\right)~dx
-\frac{C_{N,p}}{2}\into  |u(x)|^p~dx
\leq \mathcal{E}_p(u,u).
\end{split}
\end{equation}
By the definition of $\mathcal{F}_p(\cdot,\cdot)$ and the symmetry of the integrand, we obtain
\[\begin{split}
    & \frac{1}{C_{N,p}} \mathcal{F}_p(u,u) = \frac{1}{2} \intb \frac{\Upsilon(u(x),u(y),u(x),u(y))}{|x-y|^{N}} ~dx ~dy\\
    & =  \intb \frac{h(u(x)-u(y))u(x)-h(u(x))u(x)}{|x-y|^{N}} ~dx ~dy\\
    & = \iint\limits_{\substack{x,y\in \Omega \\ \abs{x-y}\geq1}} \cdots \ + \iint\limits_{\substack{x \in \Omega, y \in \mathbb{R}^N \setminus \Omega \\ \abs{x-y}\geq1}} \cdots \ + \iint\limits_{\substack{y \in \Omega, x \in \mathbb{R}^N \setminus \Omega \\ \abs{x-y}\geq1}} \cdots \ + \iint\limits_{\substack{x, y \in \mathbb{R}^N \setminus \Omega \\ \abs{x-y}\geq1}}  \cdots = \sum_{i=1}^4 L_i.
\end{split}\]
Therefore, using Lemma \ref{elemen-2} {and $u=0$ in $\R^N\setminus\Omega$}, we have
   \[ \begin{split}
     C_{N,p} L_1 =\mathcal{F}_p(u,u) &\leq|\mathcal{F}_p(u,u)| = C_{N,p}  \iint\limits_{\substack{x,y\in \Omega \\ \abs{x-y}\geq1}} \frac{|h(u(x)-u(y))-h(u(x))||u(x)|}{|x-y|^{N}} ~dx ~dy\\
    & \leq C_{N,p} 
    \begin{cases}
    (3^{p-1}+2^{p-1}) \iint\limits_{\substack{x,y\in \Omega \\ \abs{x-y}\geq1}} |u(y)|^{p-1} |u(x)| ~dx ~dy  & \text{if} \ p \in (1,2),\\
    (p-1) \iint\limits_{\substack{x,y\in \Omega \\ \abs{x-y}\geq1}} \l(|u(y)|^{p-1} + |u(x)|^{p-1}\r) |u(x)| ~dx ~dy & \text{if} \ p \geq 2,
    \end{cases} \\
    &\leq |\Omega|C_{N,p}\max\{2(p-1),(3^{p-1}+2^{p-1})\}\|u\|_{L^p(\Omega)}^{p}.
\end{split}\]
It follows that
\begin{equation}\label{estimate-2}
\begin{split}
&-C_{N,p}\max\{2(p-1),3^{p-1}+2^{p-1}\}
|\Omega|\into  |u(x)|^p~dx\leq \mathcal{F}_p(u,u).
\end{split}
\end{equation}
Adding \eqref{estimate-1} and \eqref{estimate-2}, we obtain
\begin{equation}\label{reduced:Hardy}
    \begin{split}
&\frac{C_{N,p}}{2\mathsf{c_{p,\text{N}}}}
\into  |u(x)|^p
\ln^+\left(\frac{1}{\delta(x)}\right)~dx
-\mathsf{d_{p,\text{N}}}
\into  |u(x)|^p~dx
\leq \qform(u,u).
\end{split}
\end{equation}
By condition \eqref{assump}, we have
\[
\ln\left(\frac{1}{\delta(x)}\right)
\geq \frac{2(\alpha+\mathsf{d_{p,\text{N}}})
\mathsf{c_{p,\text{N}}}}{C_{N,p}}
\quad\text{for a.e. }x\in\Omega.
\]
Consequently, by \eqref{reduced:Hardy}, we get 
\[
\begin{split}
\alpha\into  |u(x)|^p~dx
&\leq
\frac{C_{N,p}}{2\mathsf{c_{p,\text{N}}}}
\into  |u(x)|^p
\ln^+\left(\frac{1}{\delta(x)}\right)~dx-
\mathsf{d_{p,\text{N}}}
\into  |u(x)|^p~dx\leq \qform(u,u)
\end{split}
\]
for every $u\in\XO$. Finally, the definition of $\lambda^1_{\logP}$ completes the proof.\qed

\medskip

Next, we present examples of bounded Lipschitz domains in $\R^N$
satisfying \eqref{assump}, including domains with measure
larger than $V^\ast$, defined in Remark~\ref{rem:measureomega}.

\medskip
\noindent\textbf{Example I: Thin rectangular domain.}
Let $N \geq 2$ and 
\[
\Omega_\varepsilon
=(0,L_\varepsilon)\times(0,\varepsilon)^{N-1},
\qquad
L_\varepsilon=\frac{V}{\varepsilon^{N-1}},
\]
where $V>V^\ast$ is fixed. Then
$|\Omega_\varepsilon|=V$ and
$\delta(x)\leq\varepsilon/2$ for every
$x\in\Omega_\varepsilon$. Thus, \eqref{assump} is
satisfied provided
\[
\varepsilon\leq
2 \exp\left(
\frac{-2(\alpha+\mathsf d_{p,\text{N}})
\mathsf c_{p,\text{N}}}{C_{N,p}}
\right)\ \text{and consequently $\lambda^1_{\logP}\geq\alpha>0$.}
\]
\medskip
\noindent\textbf{Example II: Thin annulus.}
Let $N\geq 2$ and
\[
\Omega_\varepsilon
=\mathbb B_{R_\varepsilon}(0)
\setminus\overline{\mathbb B_{R_\varepsilon-\varepsilon}(0)},
\]
where, for given $\varepsilon>0$ and $V>V^\ast$, we choose
\[
R_\varepsilon
=
2\varepsilon+
\left(
\frac{V}{N |\mathbb B_1(0)|\eps}
\right)^{\frac{1}{N-1}}.
\] 
Then,
\[
\begin{aligned}
|\Omega_\varepsilon|= N|\mathbb{B}_1(0)|
 \int_{R_\varepsilon- \varepsilon}^{R_\varepsilon}
   r^{N-1}\,dr \geq N|\mathbb{B}_1(0)|\varepsilon
   (R_\varepsilon-\varepsilon)^{N-1}
   > V > V^\ast.
\end{aligned}
\]
Since the annulus has thickness $\varepsilon$, we have
$
\delta(x)\leq\frac{\varepsilon}{2}
\ \text{for every }x\in\Omega_\varepsilon.
$
Therefore, the same bound on
$\varepsilon$ as in Example I ensures
$\lambda^1_{\logP}\geq\alpha>0$.

\medskip
\noindent\textbf{Example III: Maze/Spiral type domains.}
Consider a maze or spiral-shaped domain
$\Omega_\varepsilon$ of fixed volume $V>V^\ast$,
constructed as a thin tubular region of width
$\varepsilon$. Then,
$\delta(x)\leq\varepsilon/2$ for every
$x\in\Omega_\varepsilon$. Consequently, the same
bound on $\varepsilon$ as in Example I ensures
$\lambda^1_{\logP}\geq\alpha>0$.

\bigskip
It is easy to see that for suitable choice of $\eps$, all the above examples satisfy \eqref{rel-dens}.
These examples show that condition \eqref{assump} can ensure positivity of $\lambda^1_{\logP}$ even when $|\Omega|>V^\ast$. 

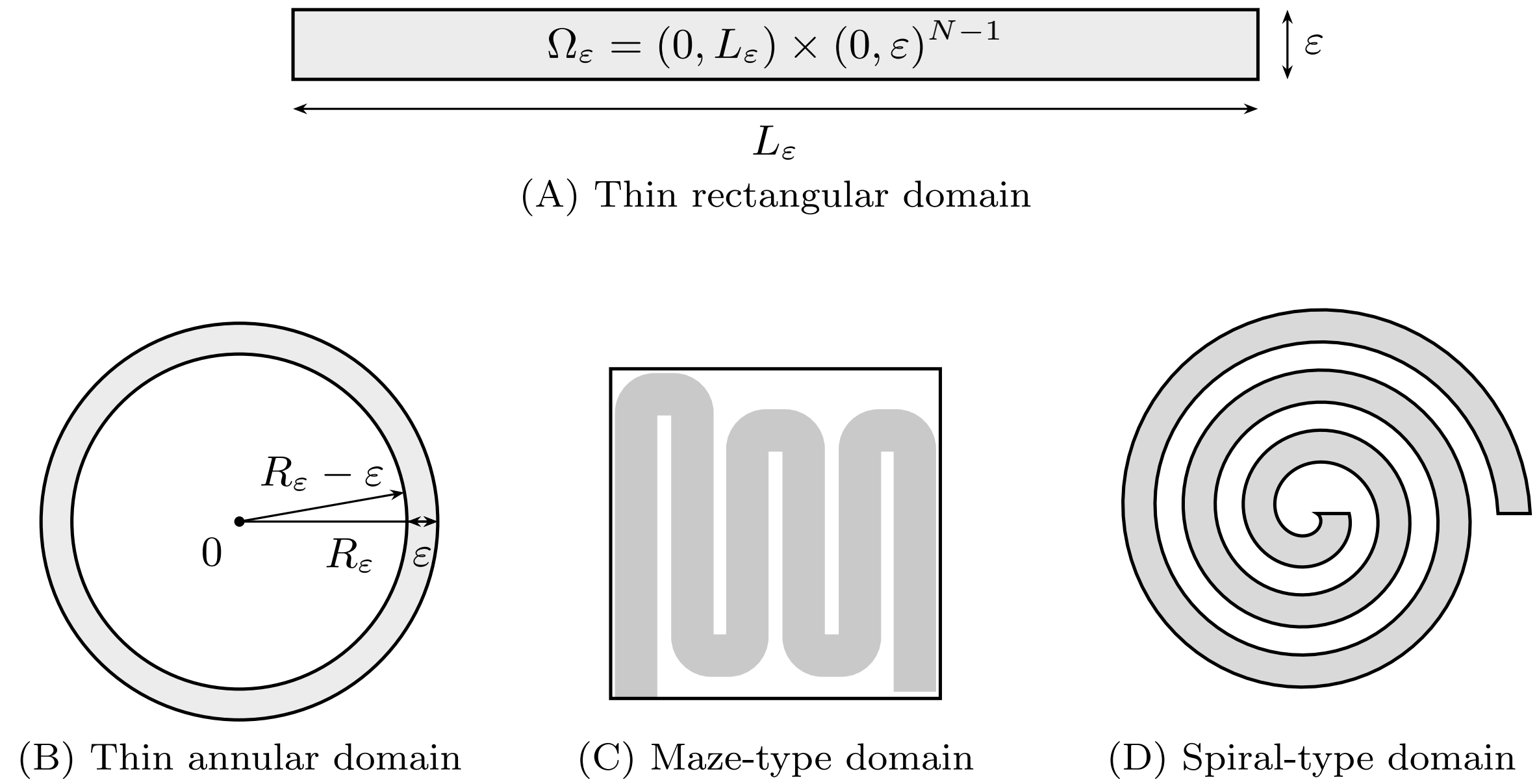
\begin{figure}[ht]
\centering
\resizebox{\linewidth}{!}{%
\begin{tikzpicture}[
    x=1cm, y=1cm,
    font=\small,
    outline/.style={draw=black, line width=0.7pt},
    dimension/.style={
        {Stealth[length=3pt]}-{Stealth[length=3pt]},
        line width=0.45pt
    },
    radius arrow/.style={-{Stealth[length=3pt]}, line width=0.45pt}
]

\begin{scope}[shift={(4.0,3.30)}]
    \draw[outline,fill=gray!15]
        (-3.60,0) rectangle (3.60,0.52);
    \node at (0,0.26)
        {$\Omega_\varepsilon=(0,L_\varepsilon)
          \times(0,\varepsilon)^{N-1}$};

    \draw[dimension] (-3.60,-0.22) -- (3.60,-0.22)
        node[midway,below] {$L_\varepsilon$};
    \draw[dimension] (3.82,0) -- (3.82,0.52)
        node[midway,right] {$\varepsilon$};

    \node at (0,-0.88) {\footnotesize{(A) Thin rectangular domain}};
\end{scope}

\begin{scope}
    \path[outline,fill=gray!15,even odd rule]
        (0,0) circle[radius=1.48]
        (0,0) circle[radius=1.25];

    \fill (0,0) circle[radius=1.1pt]
        node[below left] {$0$};

    \draw[radius arrow] (0,0) -- (10:1.25)
        node[midway,above] {$R_\varepsilon-\varepsilon$};
    \draw[radius arrow] (0,0) -- (1.48,0)
        node[pos=0.56,below] {$R_\varepsilon$};

    \draw[dimension] (1.25,0) -- (1.48,0)
        node[midway,below=2pt] {$\varepsilon$};

    \node at (0,-1.78) {\footnotesize{(B) Thin annular domain}};
\end{scope}

\begin{scope}[xshift=4cm]
    \begin{scope}
        \clip (-1.23,-1.32) rectangle (1.23,1.14);
        \draw[
            gray!42,
            line width=9pt,
            rounded corners=4pt,
            line cap=butt
        ]
            (-1.04,-1.32) -- (-1.04,0.95)
            -- (-0.62,0.95) -- (-0.62,-1.00)
            -- (-0.21,-1.00) -- (-0.21,0.68)
            -- (0.21,0.68) -- (0.21,-1.00)
            -- (0.63,-1.00) -- (0.63,0.68)
            -- (1.04,0.68) -- (1.04,-1.27);
    \end{scope}
    \draw[outline] (-1.23,-1.32) rectangle (1.23,1.14);
    \node at (0,-1.78) {\footnotesize{(C) Maze-type domain}};
\end{scope}

\begin{scope}[xshift=8cm,yshift=0.06cm]
    \path[outline,fill=gray!30]
        plot[domain=0:1080,samples=240,variable=\t]
            ({(0.28+0.00125*\t)*cos(\t)},
             {-(0.28+0.00125*\t)*sin(\t)})
        -- plot[domain=1080:0,samples=240,variable=\t]
            ({(0.04+0.00125*\t)*cos(\t)},
             {-(0.04+0.00125*\t)*sin(\t)})
        -- cycle;
    \node at (0,-1.84) {\footnotesize{(D) Spiral-type domain}};
\end{scope}

\end{tikzpicture}%
}
\caption*{\textbf{FIGURE.} Examples of domains with different
geometrical configurations.}
\end{figure}

\subsection{Absence of Lazer-McKenna obstruction}
In this subsection, we construct a function $u\in \XO$ such that
\[
\into  f(x)|u|^{1-\gamma}~dx<\infty
\ \ \text{for every } 0<\gamma<\infty \quad \text{and $0 \leq f \in L^{m_\ast}(\Omega)$}, \text{ where } m_\ast:=\max\l\{1,\frac{p}{p+\gamma-1}\r\}.
\]
Thus, the singular integral can remain finite for arbitrarily large singular exponents in the nonlocal setting.\\ 
\medskip
\noindent \textbf{\textit{Proof of Proposition \ref{integrability-example}:}} 
When $\gamma \in (0,1)$, for every $u \in \XO$, applying H\"older inequality together with the continuous embedding in Proposition \ref{cpct-embed} yields
\[
\into f(x)|u|^{1-\gamma}~dx
\leq \|f\|_{L^{m_\ast}(\Omega)}\|u\|_{L^p(\Omega)}^{1-\gamma}
\leq S^{\frac{1-\gamma}{p}}\|f\|_{L^{m_\ast}(\Omega)}\|u\|_{\XO}^{1-\gamma}
< \infty.
\]
When $\gamma = 1$, since $\into f(x)~dx < \infty$, it follows immediately that $\into f(x)|u|^{1-\gamma}~dx = \into f(x)~dx < \infty$ for every $u \in \XO$.

Let $\gamma>1, \ \chi_\Omega$ denote the characteristic function on $\Omega.$ To show \eqref{compati-cond}, it is enough to claim that $\chi_\Omega \in \XO.$
It is immediate that $\chi_\Omega\in L^p(\Omega).$
By symmetry of the integrand, we obtain
\[
I:=\inta \frac{|\chi_\Omega(x)-\chi_\Omega(y)|^p}{|x-y|^N}~dy~dx =2\into \int_{\substack{y\in\Omega^c\\
|x-y|\leq 1}}
\frac{1}{|x-y|^N}~dy~dx.
\]
Using $|x-y|\geq \delta(x)$ for $y\in\Omega^c$ and $\ln t \leq t$ for $t \geq 1$, we get
\[
\begin{aligned}
I
\leq 2\into
\int\limits_{\substack{\delta(x)\leq |x-y|\leq 1}}
\frac{1}{|x-y|^N}~dy~dx & = 2 |\mathbb S^{N-1}| \into
\ln\left(\frac{1}{\delta(x)}\right)~dx \leq  2 |\mathbb S^{N-1}| \into \delta(x)^{-1/2}<\infty,
\end{aligned}
\]
Hence $\chi_\Omega \in \XO.$ This completes the proof.
\qed
\section{Analysis of the purely singular problem} \label{sec:pure-singular}

This section is devoted to the study of problem \eqref{main_problem-1}. 

\subsection{Non existence result} In this subsection, we show that the problem \eqref{main_problem-1} admits no weak solution when the first eigenvalue of the Logarithmic $p$-Laplacian is non-positive.\\ \medskip
\noindent \textbf{\textit{Proof of Theorem \ref{nonexist}:}} Suppose $u$ is a weak solution to \eqref{main_problem-1} in the sense of Definition \ref{weak-sol-def-puresing}. Then,
\[\qform(u,\ph)=\into f(x)u^{-\gamma}\ph ~dx \quad \text{for every } \ph\in\XO.\]
Testing the above equation with $\zeta_1$ (the positive eigenfunction corresponding to $\lambda^1_{\logP}),$ we get
\[\lambda^1_{\logP}\into \zeta_1^{p-1}u ~dx=\qform(u,\zeta_1)=\into f(x)u^{-\gamma}\zeta_1 ~dx>0. \]
This further implies $\lambda^1_{\logP}>0,$ which is a contradiction. This completes the proof.

\subsection{Existence results}
We establish the existence of at least one weak solution by considering three cases in succession: $\gamma\in(0,1)$, $\gamma=1$ and $\gamma>1$.
Throughout this section, we assume that $\lambda^1_{\logP}>0$. 

\subsubsection{Weakly singular regime: \texorpdfstring{$0<\gamma<1$}{0 < gamma <= 1}}
Here we assume that $f>0$ a.e. in $\Omega$, $f\in L^m(\Omega)$, $m:=\frac{p}{p+\gamma-1}$.
Let $J_\gamma:\XO\to\R$ defined as
\begin{equation}\label{fn-energy<1}
J_\gamma(u)=\frac1p \displaystyle\qform(u,u)
- \frac{1}{1-\gamma}\displaystyle\into f(x)|u|^{1-\gamma}~dx
\end{equation}
be the associated energy functional. In view of Theorem \ref{thm:embd:results}, it is easy to see that $J_\gamma$ is well defined.
Define the {\it Nehari manifold} as
\[\begin{split}
\mathcal{N}_{\gamma}
&:=
\{
u\in \XO\setminus\{0\}:\,
\qform(u,u)
-
\into f(x)|u|^{1-\gamma}~dx
=0\}.\end{split}
\] 

\begin{lemma}
\label{fibermap<1}
Let $\lambda^1_{\logP}>0$. For any
$
u\in \XO\setminus\{0\}$
the fibering map $\psi_u:\R^+\to\R$ defined by
\[
\psi_u(t)=J_\gamma(tu)
\]
has a unique critical point $t_\gamma$ corresponding to a point of minimum. Moreover, $t_\gamma u \in \mathcal{N}_\gamma.$
\end{lemma}
\begin{proof}
The fibering map is given by
\[
\psi_u(t)=
\frac{t^{p}}{p}\qform(u,u)
-
\frac{t^{\,1-\gamma}}{1-\gamma}
\into f(x) |u|^{1-\gamma}~dx.
\]
Differentiating w.r.t. $t$, we get
\[
\psi_u'(t)
=
t^{p-1}\qform(u,u)
-
t^{-\gamma}
\into f(x) |u|^{1-\gamma}~dx. 
\]
Since $\lambda^1_{\logP}>0$ and $u \not \equiv 0$, by \eqref{evp}, we have $\qform(u,u)\geq0$. Therefore,
\[
t_\gamma=t_\gamma(u)
:=
\left(
\frac{
 \into f(x) |u|^{1-\gamma}~dx
}{
\qform(u,u)
}
\right)^{\frac{1}{p+\gamma-1}},
\]
is a critical point of $\psi_u$. Hence, $t_\gamma u\in \mathcal{N}_\gamma.$
Moreover,
\[\begin{split}\psi_u''(t_\gamma)=t_\gamma^{p-2}\l[(p-1)\qform(u,u)+\gamma t_\gamma^{1-p-\gamma}\into f(x)u^{1-\gamma}~dx\r]=t^{p-2}_\gamma\qform(u,u)(p+\gamma-1)>0.
\end{split}\]
Thus, the point $t_\gamma$ corresponds to the minimum of the function $\psi_u$.
\end{proof}

\begin{lemma}
\label{lem:Nc_props<1}
The functional $J_\gamma$, defined in \eqref{fn-energy<1}, is bounded below on $\mathcal{N}_\gamma$ and $\inf\limits_{\mathcal N_\gamma} J_\gamma<0.$
\end{lemma}
\begin{proof}
Using \eqref{evp} and H\"older inequality, we have
    \[\begin{split}
    J_\gamma(u)
    &=\frac{1}{p}\qform(u,u) - \frac{1}{1-\gamma}\displaystyle\into f(x)|u|^{1-\gamma} ~dx \geq \lambda^1_{\logP}\|u\|_{L^p(\Omega)}^p - \frac{1}{1-\gamma}\displaystyle\|f\|_{L^{m}(\Omega)}\|u\|_{L^p(\Omega)}^{1-\gamma}.
    \end{split}
    \]
By Lemma \ref{min-lemma}, the function $t\mapsto\l(\lambda^1_{\logP}t^p-\frac{1}{1-\gamma}t^{1-\gamma}\r)$ is bounded below.
Thus, we conclude that $J_\gamma$ is bounded below on $\mathcal{N}_\gamma$. Now, let $v\in\mathcal{N}_\gamma.$ Then,
\[\inf_{\mathcal{N}_\gamma}J_\gamma\leq J_\gamma(v)=\l(\frac{1}{p}-\frac{1}{1-\gamma}\r)\into f|v|^{1-\gamma}~dx<0.\] This completes the proof.
\end{proof}
In view of Lemmas \ref{fibermap<1} and \ref{lem:Nc_props<1}, denote
\begin{equation*}
   c^\ast_\gamma=\inf\limits_{\mathcal{N}_{\gamma}} J_\gamma(u)
\end{equation*}
\begin{lemma}
\label{lem:minimizing_seq<1}
There exists a minimizing sequence $(u_n)_{n\in\N} \subseteq \mathcal{N}_\gamma$ such that $J_\gamma(u_n) \to c^\ast_\gamma$, $u_n\rightharpoonup u_\gamma$ in $\XO$,
\[
\text{$J_\gamma(u_\gamma) = \inf\limits_{\mathcal{N}_{\gamma}} J_\gamma(u), \quad u_\gamma\geq 0 \ \text{in} \ \Omega\quad \text{and} \quad u_\gamma \in \mathcal{N}_\gamma$.}
\] 
\end{lemma}
\begin{proof}
By Lemma \ref{lem:Nc_props<1}, there exist a minimizing sequence $(u_n)_{n\in\N} \subseteq \mathcal{N}_\gamma$ such that $J_\gamma(u_n) \to c_\gamma^\ast.$ 
Since $J_\gamma(u)\geq J_\gamma(|u|)$, without loss of generality, we can assume that $u_n\geq 0$ a.e. in $\Omega$ for every $n\in\mathbb{N}$. By using the definition of $\lambda^1_{\logP}$,  $\lambda^1_{\logP}>0$ and applying the  H\"older inequality, we have,
\[\begin{split}
   c^\ast_\gamma+1 \geq J_\gamma(u_n)
    &=\frac{1}{p}\qform(u_n,u_n) - \frac{1}{1-\gamma}\displaystyle\into f(x)u_n^{1-\gamma} ~dx\\
    & \geq \frac{1}{p}\lambda^1_{\logP}\|u_n\|_{L^p(\Omega)}^p - \frac{1}{1-\gamma}\displaystyle\|f\|_{L^m(\Omega)}\|u_n\|_{L^p(\Omega)}^{1-\gamma} \quad \text{for}
 \ n \geq n_0.    
 \end{split}
    \]
     Using the above estimate and Lemma \ref{min-lemma} (ii), we get \begin{equation}\label{pnor<1}\|u_n\|_{L^p(\Omega)} \leq C' ,\end{equation} for a constant $C'>0$.
Now, using the definition of $\qform(\cdot,\cdot)$ and Lemma \ref{diff-F_p}, we get
\[\begin{split}
   c^\ast_\gamma+1 \geq J_\gamma(u_n)
    &\geq \frac{1}{p}\mathcal{E}_p(u_n,u_n)-\frac{(b+|\rho
    _N|)}{p}\|u_n\|_{L^p(\Omega)}^p - \frac{1}{1-\gamma}\displaystyle\|f\|_{L^m(\Omega)}\|u_n\|_{L^p(\Omega)}^{1-\gamma}
    \end{split}
    \]
Using \eqref{pnor<1} in the above estimate, we get $\|u_n\|_{\XO} \leq C''$, where $C''>0$ is a constant. This yields $u_n \rightharpoonup u_\gamma$ in $\XO$. By Proposition \ref{cpct-embed}, we get $u_n \to u_\gamma$ in $L^p(\Omega)$ and a.e. in $\Omega.$ This also implies $u_\gamma \geq 0$ a.e. in $\Omega.$ Note that by \cite[Lemma A.1]{Willem} and Young's inequality, there exists a function $V\in L^p(\Omega)$ such that $|fu_n^{1-\gamma}|\leq |f||V|^{1-\gamma} \leq \frac{1}{m} |f|^m + \frac{p}{1-\gamma} |V|^p \in L^1(\Omega).$ 
This together with the Lebesgue dominated convergence theorem, we obtain \begin{equation}\label{limintegral}
\lim\limits_{n\to \infty}\into fu_n^{1-\gamma}~dx=\into fu_\gamma^{1-\gamma}~dx.
\end{equation}

Next, we claim that $u_\gamma\not \equiv0.$ Using the weak lower semi-continuity of the norm, the fact that $u_n\to u_\gamma$ in $L^p(\Omega)$, \eqref{limintegral}, $J_\gamma(0)=0$ and Lemma \ref{lem:Nc_props<1}, we get
\[J_\gamma(u_\gamma)\leq \liminf_{n\to \infty} J_\gamma(u_n)=\inf_{\mathcal{N}_\gamma} J_\gamma<0.\] Thus, $u_\gamma\not\equiv 0.$
Now, by Lemma \ref{fibermap<1}, there exists a $t_\gamma>0$ such that
$t_\gamma  u_\gamma\in\mathcal{N}_{\gamma}$.
Therefore, 
\[
\inf_{v\in\mathcal{N}_{\gamma}} J_\gamma(v)\leq J_\gamma(t_\gamma u_\gamma)
\leq J_\gamma(u_\gamma)
\leq 
\liminf_{n\to\infty}J_\gamma(u_n)
=
\inf_{v\in\mathcal{N}_{\gamma}}J_\gamma(v).
\]
Thus, $t_\gamma=1$, $u_\gamma \in \mathcal{N}_{\gamma}$ and  $J_\gamma(u_\gamma) = \inf\limits_{\mathcal{N}_{\gamma}} J_\gamma(u).$
\end{proof}

\begin{lemma}\label{lem:positivity<1}
Let $u_\gamma$ be the minimizer of energy on $\mathcal{N}_\gamma$ obtained in Lemma \ref{lem:minimizing_seq<1}. Then, $u_\gamma >0$ a.e. in $\Omega$ and the following inequality holds
\begin{equation}
\label{positivity<1}
\qform(u_\gamma,\ph)
-
\into f(x) u_\gamma^{-\gamma}\ph~dx
\geq 0
\quad  
\text{for all } 0\leq \ph\in\XO,\ \ph \not\equiv 0.
\end{equation}
\end{lemma}
     
\begin{proof}
We divide the proof into several claims:\\
\noindent\textbf{Claim 1:} There exists $\epsilon, \delta>0$ such that
\[
J_\gamma(u_\gamma) \leq J_\gamma(u_\gamma + t h) \quad \text{for all}\ h \in \XO
\]
and $t \in P_\delta:= \{t \in [0,\delta]: t h \in B_\epsilon(0)\}.$

We define the map
\[
F:\XO\times(0,\infty)\to\mathbb{R}
\]
by
\[
F(v,s)=\psi_{u_\gamma+v}'(s),
\]
where $\psi_{u_\gamma+v}$ is the fibering map defined in Lemma \ref{fibermap<1}.
Since $u_\gamma\in\mathcal{N}_\gamma$, we have
\[
F(0,1)=\psi_{u_\gamma}'(1)=0
\quad 
\text{and}
\quad
\frac{\partial F}{\partial s}(0,1)
=\psi_{u_\gamma}''(1)>0.
\]
Therefore, by the implicit function theorem \cite[Pg. 115]{Berger}, there exist
$\epsilon>0$ and a continuous function
$
\eta:B_\epsilon(0)\to(0,\infty)
$
such that
\[
\eta(0)=1
\quad\text{and}\quad
F(v,\eta(v))=0
\]
for all $v\in B_\epsilon(0)$.
Consequently,
\[
\psi_{u_\gamma+v}'(\eta(v))=0.
\]
Moreover, by the continuity of
$\psi_{u_\gamma+v}''$ and the fact that
$\psi_{u_\gamma}''(1)>0$, by choosing $\epsilon>0$
sufficiently small, we obtain
$
\psi_{u_\gamma+v}''(\eta(v))>0
$
for all $v\in B_\epsilon(0)$.
Hence,
$
\eta(v)(u_\gamma+v)\in\mathcal{N}_\gamma.
$
Now, since $u_\gamma$ is a minimizer of $J_\gamma$ on
$\mathcal{N}_\gamma$, we have
\[
J_\gamma(u_\gamma)
\leq J_\gamma\big(\eta(t h)(u_\gamma+t h)\big) \quad \text{for all $th\in B_\epsilon(0)$.}
\]
Taking $\delta>0$ sufficiently small and using the fact that $\eta(th)$ corresponds to the point of minimum of the fibering map $\psi_{u+th}$, we obtain
\[
J_\gamma\big(\eta(th)(u_\gamma+th)\big)
\leq J_\gamma(u_\gamma+th)
\]
for all $t\in P_\delta$.
Combining the above inequalities, we conclude that
\[
J_\gamma(u_\gamma)\leq J_\gamma(u_\gamma+th)
\]
for all $h\in \XO$ and
$
t\in P_\delta
:=\{t\in[0,\delta]:th\in B_\epsilon(0)\}.$
This establishes the claim.\\
\medskip
\noindent\textbf{Claim 2}: $u_\gamma>0$ a.e. in $\Omega$.\\
From Lemma \ref{lem:minimizing_seq<1}, we already know that
$
u_\gamma\geq 0 \ \text{a.e. in }\Omega.
$
To prove the strict positivity, we argue by contradiction.
Suppose that there exists a set $K\subseteq\Omega$ with
positive measure such that
$
u_\gamma\equiv 0 \ \text{in }K.
$
Applying \textbf{Step 1} with
$\ph\in \XO$ satisfying $\ph>0$ and
letting $t\in P_\delta\setminus\{0\}$, we have
$
u_\gamma+t\ph>0 \ \text{in }K
$
and we obtain
\begin{align*}
0 \leq J_\gamma(u_\gamma+t\ph)-J_\gamma(u_\gamma)
&=
\qform(u_\gamma+t\ph,u_\gamma+t\ph)-\qform(u_\gamma,u_\gamma)
-\int_\Omega
f(x)\left[
\frac{(u_\gamma+t\ph)^{1-\gamma}-u_\gamma^{1-\gamma}}{1-\gamma}
\right]\\& <
\qform(u_\gamma+t\ph,u_\gamma+t\ph)-\qform(u,u)
-\frac{t^{1-\gamma}}{1-\gamma}
\int_K f(x)\ph^{1-\gamma}\,dx.
\end{align*}
Dividing by $t>0$ and passing to the limit as
$t\to0$ in the above estimate, we conclude that
\[
\lim_{t\to0}
\frac{J_\gamma(u_\gamma+t\ph)-J_\gamma(u_\gamma)}{t}
=-\infty,
\]
which is a contradiction. Thus,
$
u_\gamma>0 \ \text{a.e. in }\Omega.
$

\medskip
\noindent\textbf{Claim 3:} \eqref{positivity<1} holds true.

Let $0\leq \ph\in\XO, \ph \not\equiv 0$ and the sequence of nonnegative and
measurable functions $\zeta_n:\Omega\to\mathbb{R}$
defined by
\[
\zeta_n(x)
=
\frac{f(x)(u_\gamma(x)+t_n\ph(x))^{1-\gamma}
-f(x)u_\gamma(x)^{1-\gamma}}{t_n(1-\gamma)},
\]
where $\{t_n\}_{n\in\mathbb N}$ is a decreasing sequence
such that $t_n\to0$ as $n\to\infty$.
It is easy to see that as $n\to\infty,$
\[
\zeta_n\to
fu_\gamma^{-\gamma}\ph
\quad\text{for a.e. }x\in\Omega.
\]
Using Fatou's lemma, we get
\[
\int_\Omega
f(x)u_\gamma^{-\gamma}\ph\,dx
\leq
\liminf_{n\to\infty}
\int_\Omega
\zeta_n(x)\,dx.
\]
Moreover, using \cite[Lemma 4.3]{Arora-Giacomoni-Hajaiej-Vaishnavi}, it is easy to see that
\begin{equation*}
    \frac{1}{t_n}\l(\qform(u_\gamma+t_n \ph, u_\gamma+t_n\ph)-\qform(u_\gamma,u_\gamma)\r) \to p\qform(u_\gamma,\ph) \ \text{as} \ n\to\infty.
\end{equation*}
Arguing similarly to \textbf{Step 2} and applying again
\textbf{Step 1}, we obtain
\begin{align*}
0\leq \frac{J_\gamma(u_\gamma+t_n\ph)-J_\gamma(u_\gamma)}{t_n}
&=
\frac{1}{t_n}\l(\qform(u_\gamma+t_n\ph,u_\gamma+t_n\ph)-\qform(u_\gamma,u_\gamma)\r)
\\&\qquad\qquad-\frac{1}{t_n(1-\gamma)}
\int_\Omega
f(x)\left[
(u_\gamma+t_n\ph)^{1-\gamma}-u_\gamma^{1-\gamma}
\right]~dx.
\end{align*}
Letting $n\to\infty$ in the above inequality, we get the desired estimate \eqref{positivity<1} and we also infer
that
$
fu_\gamma^{-\gamma}\ph\in L^1(\Omega).
$
\end{proof}

Next, we recall an alternative representation of the nonlinear form $\qform(\cdot,\cdot)$ (see \cite[Proposition 4.5]{Dyda-Jarohs-Sk}). For every $u,v\in\XO,$
\begin{equation}\label{omega-rep-operator}
\begin{split}
\qform(u,v)
& =
\frac{C_{N,p}}{2}
\iint_{\Omega \times \Omega}
\frac{h(u(x)-u(y))(v(x)-v(y))}
{|x-y|^N}
\, dx~dy\\
& \qquad \qquad \qquad \qquad  +
\int_{\Omega}
\bigl(h_{\Omega}(x)+\rho_N\bigr)
h(u(x))v(x)~dx.
\end{split}
\end{equation}
\noindent \textbf{\textit{Proof of Theorem \ref{exist<1}:}}
By Lemmas \ref{lem:Nc_props<1}, \ref{lem:minimizing_seq<1}, and
\ref{lem:positivity<1}, there exists a nonnegative minimizer $u_\gamma\in\mathcal{N}_{\gamma}$ of $J_\gamma$ over
$\mathcal{N}_{\gamma}$, which satisfies \eqref{positivity<1}. For any $a\in\R$, let $a^{+}:=\max\{a,0\}$ and $a^{-}:=\max\{-a,0\}.$ Now, let
\[
\ph\equiv (u_\gamma+\eps \varkappa)^{+}
\in\XO
\]
for arbitrary $ \varkappa\in\XO$, $\eps>0$. Then, $\ph =(u_\gamma+\eps \varkappa)+(u_\gamma+\eps \varkappa)^-$. Using \eqref{positivity<1} and the facts that $u_\gamma>0$ a.e. in $\Omega$, $u_\gamma \in \mathcal{N}_{\gamma}$, we get
\[
\begin{split}
0&\leq
\qform(u_\gamma,\ph)
-
\into f(x)u_\gamma^{-\gamma}\ph~dx
\\&
=
\qform(u_\gamma,u_\gamma)+\eps\qform(u_\gamma, \varkappa)+\qform(u_\gamma,(u_\gamma+\eps \varkappa)^{-})
-
\into f(x)u_\gamma^{1-\gamma}~dx-\eps\into f(x)u^{-\gamma} \varkappa~dx\\&\qquad\qquad-\int_{\Omega} f(x)u_\gamma^{-\gamma}(u_\gamma+\eps \varkappa)^-~dx\\&=\eps\l(\qform(u_\gamma, \varkappa)-\into f(x)u_\gamma^{-\gamma} \varkappa~dx\r)+\qform(u_\gamma,(u_\gamma+\eps \varkappa)^{-}).
\end{split}
\]
As $\eps\to 0$, in order to claim
\[
\qform(u_\gamma, \varkappa)
-
\into f(x)u_\gamma^{-\gamma} \varkappa~dx
\geq 0,
\]
it remains to show that \begin{equation}\label{claim}\lim\limits_{\eps\to 0} \frac{\qform(u_\gamma,(u_\gamma+\eps \varkappa)^-)}{\eps}=0.\end{equation}
Let $\eta = u_\gamma + \eps \varkappa$ and denote $\Omega_\eps := \{x \in \Omega : u_\gamma(x) + \eps \varkappa(x) < 0\}$. 
Define
\[
V_{\gamma,\eps}(x,y) = \frac{h(u_\gamma(x) - u_\gamma(y))(\eta^-(x) - \eta^-(y))}{|x-y|^{N}}
\quad \text{and} \quad
V_\gamma(x,y) = \frac{h(u_\gamma(x) - u_\gamma(y))( \varkappa(x) -  \varkappa(y))}{|x-y|^{N}}.
\]
By \eqref{omega-rep-operator}, we have
\begin{equation}\label{representation}\qform(u_\gamma,(u_\gamma+\eps \varkappa)^-)=\iint\limits_{\Omega\times\Omega} V_{\gamma,\eps}(x,y) ~dx~dy+\into (h_\Omega(x)+\rho_N) h(u_\gamma(x))\eta^-(x)~dx.\end{equation}
Since $\eta^- = 0$ on $\Omega_\eps^c$, we have $V_{\gamma,\eps}(x,y) = 0$ on $\Omega_\eps^c \times \Omega_\eps^c$. By decomposing $\Omega\times \Omega$ yields
\begin{equation}\label{eq:decomp}
\iint\limits_{\Omega \times \Omega} V_{\gamma,\eps}(x,y)\,dx\,dy
= \iint\limits_{\Omega_\eps \times \Omega_\eps} V_{\gamma,\eps}(x,y)\,dx\,dy
+ 2\iint\limits_{\Omega_\eps \times \Omega_\eps^c} V_{\gamma,\eps}(x,y)\,dx\,dy.
\end{equation}
We now bound $V_{\gamma,\eps}(x,y)$ pointwise on the two remaining subdomains:

\begin{enumerate}
    \item[\textnormal{(i)}] {\it On $\Omega_\eps \times \Omega_\eps$:} Since $\eta^-(z) = -u_\gamma(z) - \eps \varkappa(z)$ for a.e.\ $z \in \Omega_\eps$, we have
    \begin{align*}
    (u_\gamma(x) - u_\gamma(y))(\eta^-(x) - \eta^-(y))
    &= -(u_\gamma(x) - u_\gamma(y))^2- \eps(u_\gamma(x) - u_\gamma(y))( \varkappa(x) -  \varkappa(y)) \\
    &\le \eps\bigl|(u_\gamma(x) - u_\gamma(y))( \varkappa(x) -  \varkappa(y))\bigr|,
    \end{align*}
which gives $V_{\gamma,\eps}(x,y) \le \eps |V_\gamma(x,y)|$ a.e.\ in $\Omega_\eps \times \Omega_\eps$.

    \item[\textnormal{(ii)}] {\it On $\Omega_\eps \times \Omega_\eps^c$:} Here $\eta^-(x) = -u_\gamma(x) - \eps \varkappa(x) > 0$, and $0 \ge -u_\gamma(y) - \eps \varkappa(y)$. If $u_\gamma(x) - u_\gamma(y) \ge 0$, multiplying $0 \ge -u_\gamma(y) - \eps \varkappa(y)$ by $u_\gamma(x) - u_\gamma(y)$ preserves the inequality and yields
    \begin{align*}
    (u_\gamma(x) - u_\gamma(y))(\eta^-(x) - \eta^-(y))
    &\le (u_\gamma(x) - u_\gamma(y))\bigl((-u_\gamma(x) - \eps \varkappa(x)) - (-u_\gamma(y) - \eps \varkappa(y))\bigr) \\
    &\le -\eps(u_\gamma(x) - u_\gamma(y))( \varkappa(x) -  \varkappa(y)) \le \eps\bigl|(u_\gamma(x) - u_\gamma(y))( \varkappa(x) -  \varkappa(y))\bigr|.
    \end{align*}
Conversely, if $u_\gamma(x) - u_\gamma(y) < 0$, then $(u_\gamma(x) - u_\gamma(y))(\eta^-(x) - \eta^-(y)) = (u_\gamma(x) - u_\gamma(y))\eta^-(x) < 0$. In either case, we get $V_{\gamma,\eps}(x,y) \le \eps |V_\gamma(x,y)|$ a.e.\ in $\Omega_\eps \times \Omega_\eps^c$.
\end{enumerate}
Substituting these pointwise estimates into \eqref{eq:decomp} and combining the disjoint domains, we conclude that
\begin{align*}
\iint\limits_{\Omega \times \Omega} V_{\gamma,\eps}(x,y)\,dx\,dy
&\le \eps \iint\limits_{\Omega_\eps \times \Omega_\eps} |V_\gamma(x,y)|\,dx\,dy + 2\eps\iint\limits_{\Omega_\eps \times \Omega_\eps^c} |V_\gamma(x,y)|\,dx\,dy  \le 2\eps \iint\limits_{\Omega_\eps \times \Omega} |V_\gamma(x,y)|\,dx\,dy.
\end{align*}

Now, using H\"{o}lder inequality, we have
\begin{equation}\label{eq:4.24}
\iint\limits_{\Omega_\eps \times \Omega} |V_\gamma(x,y)|\,dx\,dy
\leq \l(\iint_{\Omega\times\Omega} \frac{|u_\gamma(x)-u_\gamma(y)|^p}{|x-y|^N}~dx ~dy\r)^{\frac{p-1}{p}} \left( \iint_{\Omega_\eps \times \Omega} \frac{| \varkappa(x) -  \varkappa(y)|^p}{|x-y|^N}\,dx\,dy \right)^{\frac{1}{p}}.
\end{equation}
Moreover,
\[\iint_{\Omega_\eps \times \Omega} \frac{| \varkappa(x) -  \varkappa(y)|^p}{|x-y|^N}\,dx\,dy =\iint_{\Omega \times \Omega} \frac{| \varkappa(x) -  \varkappa(y)|^p}{|x-y|^N}\chi_{\Omega_\eps\times\Omega}(x,y)\,dx\,dy. \]
It is easy to see that
\[\frac{| \varkappa(x) -  \varkappa(y)|^p}{|x-y|^N}\chi_{\Omega_\eps\times\Omega}(x,y) \to 0 \quad \text{as} \quad \eps \to 0.\]
Now, using the fact that $\frac{| \varkappa(x) -  \varkappa(y)|}{|x-y|^{N/p}} \in L^p(\Omega\times\Omega)$ and the above pointwise convergence, by the Lebesgue dominated convergence theorem, we get 
\[
\lim_{\eps \to 0} \iint\limits_{\Omega_\eps \times \Omega} \frac{| \varkappa(x) -  \varkappa(y)|^p}{|x-y|^N}\,dx\,dy = 0.
\]
Consequently, by \eqref{eq:4.24},
\begin{equation}\label{eq:4.25}
\lim_{\eps \to 0} \iint\limits_{\Omega_\eps \times \Omega} |V_\gamma(x,y)|\,dx\,dy = 0.
\end{equation}
Now, by \eqref{h-def}, \cite[(3.6)]{Chen-Weth} and \eqref{hardy-inequ}, we have
\begin{align}\label{u-est1}\begin{split}
    \into  |h_\Omega(x)+\rho_N|| \varkappa|^{p}~dx
    &\leq 2\into \ln\l(\frac{1}{\delta(x)}\r) | \varkappa|^{p}~dx+(C_{N,p}|\Omega|+|\rho_N|)\into | \varkappa|^{p}~dx\\
    &\leq C \left(\mathcal{E}_p( \varkappa, \varkappa)+ \varkappa\|_{L^p(\Omega)}^p \right)<\infty,
\end{split}\end{align}
where $C$ is a constant depending upon $N$, $|\Omega|$ and $p$. Now, by
using the fact that $u_\gamma<-\eps \varkappa$ in $\Omega_\eps$, we get
\[\begin{split}
    \frac{1}{\eps}\into (h_\Omega(x)+\rho_N) h(u_\gamma(x))\eta^-(x)~dx&\leq \frac{1}{\eps}\into |h_\Omega(x)+\rho_N| |u_\gamma(x)|^{p-1}|\eta^-(x)|~dx\\&\leq (\eps^{p-1} + \eps^p) \into  |h_\Omega(x)+\rho_N|| \varkappa|^{p}~dx.
\end{split}\]
Consequently, using \eqref{u-est1}, we get
\begin{equation}
    \label{eq:4.26}
    \lim_{\eps\to 0}  \frac{1}{\eps}\into (h_\Omega(x)+\rho_N) h(u_\gamma(x))\eta^-(x)~dx=0\end{equation}
    Combining \eqref{eq:4.25} and \eqref{eq:4.26} in \eqref{representation}, we get \eqref{claim}.
Therefore, we arrive at
\[
0\leq
\qform(u_\gamma, \varkappa)
-\into f(x)u_\gamma^{-\gamma} \varkappa~dx.
\]
Finally, replacing $ \varkappa$ by $- \varkappa$,
we obtain
\[
\qform(u_\gamma, \varkappa)
-\into f(x)u_\gamma^{-\gamma} \varkappa~dx
=0
\quad\text{for every }
 \varkappa\in \XO.
\]
Consequently, $u_\gamma\in\XO$ is a weak solution of \eqref{main_problem-1}.
\qed

\subsubsection{Borderline regime: \texorpdfstring{$\gamma=1$}{ gamma = 1}}
In this part, we prove the existence of a weak solution to \eqref{main_problem-1} for $\gamma= 1$ via Nehari manifold method.
Here we assume that $f>0$ a.e. in $\Omega$, $f\in L^\vartheta(\Omega)$, where $\vartheta$ is a weak $\Phi$-function satisfying \eqref{theta-limit}. 

Let $J_1:\XO\to\R$ defined as
\begin{equation}\label{fn-energy=1}
J_1(u)=\frac1p \displaystyle\qform(u,u)
- \displaystyle \into f(x)\ln |u|~dx
\end{equation}
be the associated energy functional. Since $J_1$ is not well defined for every $u\in\XO$, we work on the following constraint set.
Define the {\it Nehari manifold} as
\[\begin{split}
\mathcal{N}_1
&:=
\{
u\in \XO\setminus\{0\}:\,
\qform(u,u)
-
\into f(x)~dx
=0 \quad \text{and}\quad f\ln|u|\in L^1(\Omega)\}.
\end{split}
\] 
We remark that, if $f\in L^1(\Omega)$, then
$f\ln|u|\in L^1(\Omega)$ for $u=\chi_\Omega$.
\begin{lemma}
\label{fibermap=1}
Let $\lambda^1_{\logP}>0$. For any
$
u\in \XO\setminus\{0\}$ such that $f\ln|u|\in L^1(\Omega)$,
the fibering map $\psi_u:\R^+\to\R$ defined by
\[
\psi_u(t)=J_1(tu)
\]
has a unique critical point $t_\gamma$ corresponding to a point of minimum. Moreover, $t_\gamma u \in \mathcal{N}_1.$
\end{lemma}
\begin{proof}
Let $u \in \XO\setminus\{0\}$ such that $f\ln|u|\in L^1(\Omega)$. The fibering map is given by
\[
\psi_u(t)
=\frac{t^p}{p}\qform(u,u)-\into f(x)\ln|tu|~dx.
\]
Differentiating w.r.t. $t$, we get
\[
\psi_u'(t) = t^{p-1}\qform(u,u) - t^{-1} \into f(x) ~dx.
\]
Since $\lambda^1_{\logP}>0$, by \eqref{evp}, we have $\qform(u,u)\geq0$. Therefore, $t_\gamma=t_\gamma(u) :=
\left( \frac{ \into f(x) ~dx}{\qform(u,u)
}
\right)^{\frac{1}{p}},$
is a critical point of $\psi_u$. Moreover, $\psi''_u(t_\gamma)=pt_\gamma^{p-2}\qform(u,u)>0,$ hence $t_\gamma$ is the unique point of minimum of $\psi_u.$
It is easy to see that $t_\gamma u\in \mathcal{N}_1.$
\end{proof}

\begin{lemma}
\label{lem:Nc_props=1}
There exists a constant $c_2 > 0$ such that
\begin{equation}\label{nontriv=1}
\mathcal{E}_p(u, u) \geq c_2 \quad \text{for every } u \in \mathcal{N}_1
\end{equation}
and 
the functional $J_1$, defined in \eqref{fn-energy=1}, is bounded below on $\mathcal{N}_1$.
\end{lemma}
\begin{proof}
Let $u\in\mathcal{N}_\gamma$. Set
\[
\begin{split}
F(u)&:=\displaystyle\qform(u,u)-\displaystyle\into f(x)~dx.
\end{split}
\]
It is easy that there exists a $c>0$ such that whenever $\|u\|_{\XO}<c^{\frac{1}{p}}$, $F(u)<0.$ 
But for every $u\in \mathcal{N}_1,$  $F(u)=0.$ Hence, $\mathcal{E}_p(u,u)\geq c.$
For a given $\eps>0$, by \eqref{theta-limit}, there exist constants $c_1 > 1$ (depending on $\eps$) and $t_0>1$ such that
\begin{equation*}
    \vartheta(t)\geq c_1t\ln t
    \qquad \text{for all } t\geq t_0.
\end{equation*}
Let $\vartheta^\ast$ denote the Young conjugate function
of $\vartheta$ defined in \eqref{young-conj}.
We split the supremum into two regions and obtain
\begin{align*}
    \vartheta^\ast(s)
    &=\max\left\{
    \sup_{0\leq t\leq t_0}
    (st-\vartheta(t)),
    \sup_{t\geq t_0}
    (st-\vartheta(t))
    \right\}\\
    &\leq \max\left\{
    st_0,
    \sup_{t\geq t_0}
    (st-c_1t\ln t)
    \right\}\leq \max\left\{
    st_0,
    \sup_{t>0}
    (st-c_1t\ln t)
    \right\}.
\end{align*}
A direct computation shows that the maximum of
$st-c_1t\ln t$ is attained at
$
    t=\exp\left(\frac{s}{c_1}-1\right)
$
and hence
$
    \sup\limits_{t>0}(st-c_1t\ln t)
    =\frac{c_1}{e}\exp\left(\frac{s}{c_1}\right).
$
Consequently,
\begin{equation}\label{theta-star-estimate}
    \vartheta^\ast(s)
    \leq st_0+\frac{c_1}{e}
    \exp\left(\frac{s}{c_1}\right),
    \qquad s\geq 0.
\end{equation}
Now, taking $s=(\ln |u|)^+$ in \eqref{theta-star-estimate}, we obtain
\begin{equation*}
    \vartheta^\ast((\ln |u|)^+)
    \leq t_0(\ln |u|)^+
    +\frac{c_1}{e}\left(1+|u|^{1/c_1}\right).
\end{equation*}
Integrating over $\Omega$, we get
\begin{align*}
    \into  \vartheta^\ast((\ln |u|)^+)~dx
    &\leq t_0\into (\ln |u|)^+~dx+\frac{c_1}{e}
    \left(|\Omega|+
    \into  |u|^{1/c_1}~dx\right).
\end{align*}
Using the inequalities
\begin{align*}
    \into (\ln |u|)^+~dx
    &\leq \into  |u|~dx\leq |\Omega|^{1-\frac1p}
    \|u\|_{L^p(\Omega)}
\end{align*}
and by H\"older's inequality,
\begin{align*}
    \into  |u|^{1/c_1}~dx
    &\leq |\Omega|^{1-\frac{1}{pc_1}}
    \|u\|_{L^p(\Omega)}^{1/c_1}\leq |\Omega|^{1-\frac{1}{pc_1}}
    \left(1+\|u\|_{L^p(\Omega)}\right),
\end{align*}
where we have used $c_1 > 1$.
Consequently, there exists a constant $C>0$,
depending on $c_1,t_0,p$ and $|\Omega|$, such that
\begin{equation*}
    \into 
    \vartheta^\ast((\ln |u|)^+)~dx
    \leq C\left(1+\|u\|_{L^p(\Omega)}\right).
\end{equation*}
Using this, the fact that $f\ln|u|\in L^1(\Omega)$ and H\"older inequality (\cite[Lemma 3.2.11]{Harjulehto-Hasto}), we have

\begin{align}\label{ln-est}\begin{split}\into f(x)\ln|u| ~dx&=\into f(x)(\ln|u|)^+ ~dx-\into f(x)(\ln|u|)^-~dx\\&\leq 2\|f\|_{L^{\vartheta}(\Omega)}\|(\ln|u|)^+\|_{L^{\vartheta^\ast}(\Omega)}-\into f(x)(\ln|u|)^-~dx\\
&\leq \|f\|_{L^\vartheta(\Omega)}(1+\into \vartheta^\ast((\ln|u|)^+))-\into f(\ln|u|)^-~dx\\&\leq C_1\|f\|_{L^\vartheta(\Omega)}+C\|f\|_{L^\vartheta(\Omega)}\|u\|_{L^p(\Omega)}-\into f(x)(\ln|u|)^-~dx,
\end{split}\end{align}
where $C_1=C+1.$
    Using \eqref{ln-est}, \eqref{evp} and the fact that $\lambda^1_{\logP}>0,$ we get
    \[\begin{split}
    J_1(u)
    &= \frac{1}{p}\displaystyle\qform(u,u)-\displaystyle\into f(x)\ln |u| ~dx\\&\geq \frac{\lambda^1_{\logP}}{p}\|u\|_{L^p(\Omega)}^p- C_1\|f\|_{L^\vartheta(\Omega)}-C\|f\|_{L^\vartheta(\Omega)}\|u\|_{L^p(\Omega)}+\into f(x)(\ln|u|)^-~dx.
    \end{split}
    \]
In light of the fact that $\into f(x)(\ln|u|)^-~dx\geq 0$ and Lemma \ref{min-lemma}, we conclude that $J_1$ is bounded below on $\mathcal{N}_1$.
\end{proof}

\begin{lemma}
\label{lem:minimizing_seq=1}
There exists a minimizing sequence $(u_n)_{n\in\N} \subseteq \mathcal{N}_1$ for $\inf\limits_{\mathcal{N}_1} J_1$ such that $u_n\rightharpoonup u_\gamma$ in $\XO$, $u_\gamma\geq 0$ in $\Omega$ and $u_\gamma \in \mathcal{N}_1$. Moreover, the following inequality holds
\begin{equation}
\label{positivity=1}
\qform(u_\gamma,\ph)
-
\into f(x) u_\gamma^{-1}\ph~dx
\geq 0
\ \  
\text{for every } 0\leq \ph\in\XO, \ph \not\equiv 0.
\end{equation}
\end{lemma}
\begin{proof}
Since there exist a $u\in\XO$ (in particular, the function $\chi_\Omega$) such that $f\ln|u|\in L^1(\Omega)$, by Lemma \ref{lem:Nc_props=1}, $J_1$ is bounded below on $\mathcal{N}_1$, therefore, there exist a minimizing sequence for $c^\ast_1=\inf\limits_{\mathcal{N}_1} J_1$.
In view of \cite[Lemma 4.7]{Dyda-Jarohs-Sk}, $J_1(u)\geq J_1(|u|)$, we can assume, without loss of generality, 
that $u_n\geq 0$ a.e. in $\Omega$ for every $n\in\mathbb{N}$. 
By the definition of $\lambda^1_{\logP}$, the fact that $\lambda^1_{\logP}>0$ and \eqref{ln-est}, we have, for a given $\eps>0$,
\[\begin{split}
   c^\ast_1+\eps\geq J_1(u_n)
    &=\frac{1}{p}\qform(u_n,u_n)-\into f(x)\ln |u_n| ~dx
   \\& \geq \frac{\lambda^1_{\logP}}{p}\|u_n\|_{L^p(\Omega)}^p- C_1\|f\|_{L^\vartheta(\Omega)}-C\|f\|_{L^\vartheta(\Omega)}\|u_n\|_{L^p(\Omega)}+\into f(x)(\ln|u_n|)^-~dx
    \\& \geq \frac{\lambda^1_{\logP}}{p}\|u_n\|_{L^p(\Omega)}^p-C\|f\|_{L^\vartheta(\Omega)}\|u_n\|_{L^p(\Omega)}- C_1\|f\|_{L^\vartheta(\Omega)}.
    \end{split}
    \]
     Using the and Lemma \ref{min-lemma}, we get \begin{equation}\label{pnor=1}\|u_n\|_{L^p(\Omega)} \leq C' \ \text{for some} \ C'>0.
     \end{equation}
Now, using the definition of $\qform(\cdot,\cdot)$, \eqref{ln-est} and Lemma \ref{diff-F_p}, we get
\[\begin{split}
c^\ast_1+\eps\geq J_1(u_n)
    &\geq \frac{1}{p}\mathcal{E}_p(u_n,u_n)-\frac{(b+|\rho
    _N|)}{p}\|u_n\|_{L^p(\Omega)}^p-C\|f\|_{L^\vartheta(\Omega)}\|u_n\|_{L^p(\Omega)}-C_1\|f\|_{L^\vartheta(\Omega)}.
    \end{split}
    \]
Using \eqref{pnor=1} in the above estimate, we get $\|u_n\|_{\XO} \leq C''$ for some $C''>0$. 
This yields $u_n \rightharpoonup u_\gamma$ in $\XO$. By \eqref{nontriv=1}, $u_\gamma\not\equiv 0$ and by $u_n\geq 0$ in $\Omega$, we also have $u_\gamma\geq0$ in $\Omega.$
Since $\{J_1(u_n)\}_{n\in\N}$, $\{\|u_n\|_{\XO}\}_{n\in\N}$ and $\{\|u_n\|_{L^p(\Omega)}\}_{n\in\N}$ are bounded, the sequence
$
\left\{\into  f(x)\ln u_n~dx\right\}_{n\in\N}
$
is bounded. Hence, passing to a further subsequence, we may assume that
\[
\into  f(x)\ln u_n ~dx\to L
\]
for some $L\in \R$.
Since $u_n\geq 0$, $f>0$ a.e. in $\Omega$ and the logarithmic term is finite, observe that $u_n>0$ a.e. in $\Omega$ and
$
u_n-\ln u_n\geq 0
\,\text{ a.e. in }\Omega.
$ Since $u_n\to u_\gamma$ a.e. in $\Omega$, Fatou's lemma yields
\[
\begin{aligned}
&\into  f(x)
\bigl(u_\gamma-\ln u_\gamma\bigr)~dx\leq
\liminf_{n\to\infty}
\into  f(x)
\bigl(u_n-\ln u_n\bigr)~dx.
\end{aligned}
\]
In view of Lebesgue dominated convergence theorem, it is easy to see that $\lim\limits_{n \to\infty} \into f(x)u_n ~dx = \into f(x)u_\gamma ~dx.$
Thus, we obtain
\[
\begin{aligned}
&\into  f(x) u_\gamma~dx
-\into  f(x)\ln u_\gamma~dx\leq
\into  f(x) u_\gamma~dx-L.
\end{aligned}
\]
Consequently,
$
L\leq
\into  f(x)\ln u_\gamma~dx.
$
Therefore,
\begin{equation}\label{energyest}
\inf_{u\in\mathcal N_\gamma}J_1(u)
 \geq \lim_{n\to\infty}J_1(u_n)=J_1(u_\gamma)+
\left(
\into  f(x)\ln u_\gamma~dx-L
\right)\geq J_1(u_\gamma).
\end{equation}
By Lemma \ref{fibermap=1}, there exists a $t_\gamma>0$ (corresponding to the unique point of minima of the fiber map $\psi_u$) such that
$t_\gamma u_\gamma\in\mathcal{N}_1$.
Using this and \eqref{energyest}, we get
\[
\inf_{v\in\mathcal{N}_1}J_1(v)\leq J_1(t_\gamma u_\gamma)
\leq 
J_1(u_\gamma)\leq 
\inf_{v\in\mathcal{N}_1}J_1(v).
\]
Thus, all the above inequalities turn into inequalities and we get $t_\gamma=1$ and $u_\gamma\in \mathcal{N}_1$ is a minimizer of energy. 
Repeating the same arguments as in \textbf{Claim 1} of Lemma \ref{lem:positivity<1}, we get that there exists $\epsilon, \delta>0$ such that
\begin{equation}\label{est-step1}
J_1(u_\gamma) \leq J_1(u_\gamma + t \ph) \quad \text{for all}\ \ph \in \XO
\end{equation}
and $t \in P_\delta:= \{t \in [0,\delta]: t\ph \in B_\epsilon(0)\}.$
Now, we prove that $u_\gamma>0$ a.e. in $\Omega$.
On the contrary, suppose that there exists a set $K\subseteq\Omega$ with
positive measure such that
$
u_\gamma\equiv 0 \ \text{in }K.
$
Using \eqref{est-step1} with
$\ph\in \XO$ satisfying $\ph>0$ and
letting $t\in P_\delta\setminus\{0\}$, we have
$
u_\gamma+t\ph>0 \ \text{in }K
$
and we obtain
\begin{align*}
\frac{J_1(u_\gamma+t\ph)-J_1(u_\gamma)}{t}
&=
\frac{1}{t}\l[\qform(u_\gamma+t\ph,u_\gamma+t\ph)-\qform(u_\gamma,u_\gamma)
-\int_\Omega
f(x)\left[
\ln(u_\gamma+t\ph)-\ln u_\gamma 
\right]~dx\r]\\& \to -\infty \ \text{as} \ t \to 0^+,
\end{align*}
which is a contradiction. Thus,
$
u_\gamma>0 \ \text{a.e. in }\Omega.
$
Next, we show that \eqref{positivity=1} holds. Consider the nonnegative and
measurable functions $\zeta_n:\Omega\to\mathbb{R}$
defined by
\[
\zeta_n
=
\frac{f\l[\ln (u_\gamma+t_n\ph)
-\ln u_\gamma\r]}{t_n},
\]
where $\{t_n\}_{n\in\mathbb N}$ is a decreasing sequence
such that $t_n\to0^+$ as $n\to\infty$.
Clearly, as $n\to\infty,$
\[
\zeta_n\to
fu_\gamma^{-1}\ph
\quad\text{for a.e. }x\in\Omega.
\]
Using Fatou's lemma, we get
\[
\int_\Omega
f(x)u_\gamma^{-1}\ph\,dx
\leq
\liminf_{n\to\infty}
\int_\Omega
\zeta_n\,dx.
\]
Moreover, using \cite[Lemma 4.3]{Arora-Giacomoni-Hajaiej-Vaishnavi}, it is easy to see that
\begin{equation*}
    \frac{1}{t_n}\l(\qform(u_\gamma+t_n \ph, u_\gamma+t_n\ph)-\qform(u_\gamma,u_\gamma)\r) \to p\qform(u_\gamma,\ph) \ \text{as} \ n\to\infty.
\end{equation*}
Combining the above estimates and using \eqref{est-step1}, we obtain
\begin{align*}
0\leq \frac{J_1(u_\gamma+t_n\ph)-J_1(u_\gamma)}{t_n}
&=
\frac{\l(\qform(u_\gamma+t_n\ph,u_\gamma+t_n\ph)-\qform(u_\gamma,u_\gamma)\r)}{t_n}
\\
& \quad -\frac{
\int_\Omega
f(x)\left[
\ln(u_\gamma+t_n\ph)-\ln u_\gamma
\right]~dx}{t_n}.
\end{align*}
Passing $n\to\infty$, establishes \eqref{positivity=1} and we also infer
that
$
fu_\gamma^{-1}\ph\in L^1(\Omega).
$
\end{proof}

\medskip
\noindent \textbf{\textit{Proof of Theorem \ref{exist=1}:}}
By Lemma \ref{lem:Nc_props=1} and Lemma \ref{lem:minimizing_seq=1}, there exists a nonnegative minimizer $u_\gamma \in \mathcal{N}_1$ for $J_1$ on $\mathcal{N}_1$ satisfying \eqref{positivity=1}. Now, repeating the same arguments as in the proof of Theorem \ref{exist<1}, we conclude that
$u_\gamma\in\XO$ is a weak solution to \eqref{main_problem-1}.
\qed

\subsubsection{Strongly singular regime: \texorpdfstring{$\gamma>1$}{gamma > 1}}
In this part, we prove the existence of a weak solution to \eqref{main_problem-1} for $\gamma>1$. The proof is inspired by and closely follows the approach of \cite{Sun-Zhang}. Here, we assume that $f\in L^1(\Omega)$ and $f>0$ a.e. in $\Omega.$
Let $J_\gamma:\XO\to \R$ defined as
\begin{equation}
\label{fn-energy}
J_\gamma(u)=\frac1p \qform(u,u)
+\frac{1}{\gamma-1}\into f(x)|u|^{1-\gamma}~dx
\end{equation}
be the associated energy functional. Since $J_\gamma$ is not well defined for every $u\in\XO$, we work on the following sets.
Define the {\it Nehari manifold} as
\[\begin{split}
\mathcal{N}_\gamma
&:=
\left\{
u\in \XO\setminus\{0\}:\, 
\qform(u,u)
-
\into f(x)|u|^{1-\gamma}~dx
=0
\right\}
\end{split}
\] and the {\it constraint set}
\begin{equation}
\label{constraintset}
\mathcal{M}
:=
\left\{
u\in \XO\setminus\{0\}: \, 
\qform(u,u)
-
\into f(x)|u|^{1-\gamma}~dx
\geq 0
\right\}.
\end{equation}
In view of Proposition \ref{integrability-example}, there always exists a function $u\in\XO$ such that $f|u|^{1-\gamma}\in L^1(\Omega)$.
Since $\gamma>1$,
$\mathcal{N}_\gamma$ is not anymore a closed set in $\XO$, however, the set $\mathcal{M}$ is closed in $\XO,$ therefore, we minimize the energy functional on $\mathcal{M}$.
\begin{lemma}
\label{fibermap}
Let $\lambda^1_{\logP}>0$. For any
$
u\in \XO\setminus\{0\}
 \text{ such that }
\into f(x) |u|^{1-\gamma}~dx<\infty,
$
the fibering map $\psi_u:(0,\infty)\to\R$ defined by
\[
\psi_u(t)=J_\gamma(tu)
\]
has a unique critical point $t_\gamma$ corresponding to a point of minimum. Moreover, $t_\gamma u \in \mathcal{N}_\gamma.$
\end{lemma}
\begin{proof}
The proof follows by repeating the same arguments as in Lemma \ref{fibermap<1}.
\end{proof}

\begin{lemma}
\label{lem:Nc_props}
The set $\mathcal{M}$, defined in \eqref{constraintset}, is non-empty and closed in $\XO$. Furthermore, there exists a constant $c > 0$ such that
\begin{equation}\label{nontriv}
\mathcal{E}_p(u, u) \geq c \quad \text{for every } u \in \mathcal{M}
\end{equation}
and the functional $J_\gamma$, defined in \eqref{fn-energy}, is bounded below on $\mathcal{M}$.
\end{lemma}
\begin{proof}
By Proposition \ref{integrability-example}, since there exists a $u\in \XO$ such that $
\into f(x)|u|^{1-\gamma}~dx<\infty
$. By Lemma \ref{fibermap}, for a given  $u\in\XO$ satisfying $f|u|^{1-\gamma}\in L^1(\Omega)$,
there exists a minimizer for $\psi_u$, given by $t_\gamma u \in \mathcal{N}_\gamma$ such that $J_\gamma(t_\gamma u)=\inf\limits_{k>0} J_\gamma(ku)$. Hence, $\mathcal{M}$ is non-empty.   
Now, consider a sequence $(u_k)_{k\in\N}\subseteq \mathcal{M}$ such that $u_k\to u$ in $\XO$. Therefore, by Proposition \ref{cpct-embed}, $u_k \to u$ in $L^p(\Omega)$. Consequently, by the definition of $\qform(\cdot,\cdot)$ and Lemma \ref{diff-F_p}, we have $\lim\limits_{k\to \infty} \qform(u_k,u_k)=\qform(u,u).$ Now, by Fatou's lemma, up to a subsequence, we get
\[
\begin{split}
    \qform(u,u)-\into f(x)|u|^{1-\gamma} ~dx
    \geq \qform(u_k,u_k)-\into f(x)|u_k|^{1-\gamma} ~dx+o(k)\geq 0+o(k).
\end{split}
\] 
Passing $k \to \infty$ on both sides yields $u\in \mathcal{M}$, proving that $\mathcal{M}$ is closed. 
Now, suppose there exists a sequence $(u_{n})_{n\in\N}\subseteq \mathcal{M}$ with $u_{n}\to 0$ in $\XO$. Using the reversed Hölder inequality (with exponents $\frac{1}{\gamma}$ and $\frac{1}{1-\gamma}$), Lemma \ref{diff-F_p} and the embedding in Proposition \ref{cpct-embed}, as $n\to\infty$, we obtain
\[
\begin{split}
\left(\into f^{1/\gamma}(x)~dx\right)^{\gamma}
\left(\into |u_{n}|~dx\right)^{1-\gamma}
&\leq
\into f(x)|u_{n}|^{1-\gamma}~dx\\&
\leq \qform(u_n,u_n)\leq \mathcal{E}_p(u_n,u_n)+(b+|\rho_N|)\|u_n\|_{L^p(\Omega)}^p\to 0.
\end{split}
\]
Consequently, we get $\|u_n\|_{L^1(\Omega)} \to \infty$ as $n \to\infty$, which combined with \[\|u_n\|_{L^1(\Omega)}\leq \|u_n\|_{L^p(\Omega)}|\Omega|^{1-1/p},\]yields $\|u_n\|_{L^p(\Omega)}\to \infty$, a contradiction to the fact that $\|u_n\|_{L^p(\Omega)} \to 0$.  Thus, 
\begin{equation}
    \label{lpnormbddbelow}
    \|u_n\|_{L^p(\Omega)}^p\geq \widehat{c} \quad \text{for some} \ \widehat{c}>0.
\end{equation}
 Moreover, using the above estimate and the embedding in Proposition \ref{cpct-embed}, we get
 \[S\mathcal{E}_p(u_n,u_n)\geq \|u_n\|_{L^p(\Omega)}\geq \widehat{c},\]
where $S$ is the best constant of the embedding in Proposition \ref{cpct-embed}. From this, we conclude that the inequality \eqref{nontriv} holds with $c=\frac{\widehat{c}}{S}$. Finally, if $u\in \mathcal{M}$, then
\[
J_\gamma(u)\geq \l(\frac{1}{p}+\frac{1}{\gamma-1}\r)\into f(x)|u|^{1-\gamma}~dx> 0.
\]
Thus, $J_\gamma$ is bounded below on $\mathcal{M}$.
\end{proof}

In view of Lemmas \ref{fibermap} and \ref{lem:Nc_props}, denote
\begin{equation*}
c^\ast_{\gamma,\mathcal{M}}=\inf\limits_{\mathcal{M}} J_\gamma(u)
\end{equation*}
\begin{lemma}
\label{lem:minimizing_seq}
There exists a minimizing sequence $(u_n)_{n\in\N} \subseteq \mathcal{M}$ for $c^\ast_{\gamma,\mathcal{M}}$ such that $u_n\rightharpoonup u_\gamma$ in $\XO$, $u_\gamma\geq 0$ in $\Omega$ and $u_\gamma \in \mathcal{N}_\gamma$. Moreover, the following inequality holds
\begin{equation*}
\qform(u_\gamma,\ph)
-
\into f(x)u_\gamma^{-\gamma}\ph~dx
\geq 0
\ \  
\text{for every } 0\leq \ph\in\XO,\ \ph \not\equiv 0.
\end{equation*}
\end{lemma}
\begin{proof}
By Lemma \ref{lem:Nc_props}, $J_\gamma$ is bounded below on $\mathcal{M}$, therefore, we turn to $c^\ast_{\gamma,\mathcal{M}}$. Since $\mathcal{M}$ is closed, by the Ekeland's variational principle (\cite[Corollary 3.4]{Ekeland}), we examine the
best minimizing sequence for $\inf\limits_{\mathcal{M}} J_\gamma$, {\it i.e.},
$(u_{n})_{n\in\N}\subseteq \mathcal{M}$ satisfying
\begin{enumerate}
\item[(i)] $J_\gamma(u_{n})\leq \inf_{\mathcal{M}} J_\gamma+\frac{1}{n}$ and 
\item[(ii)]
\begin{equation}
\label{evp-ii}
J_\gamma(u_{n})\leq J_\gamma(w)+\frac{1}{n} \|u_n-w\|_{\XO}
\ \  \text{for every } w\in \mathcal{M}.
\end{equation}
\end{enumerate}
In view of \cite[Lemma 4.7]{Dyda-Jarohs-Sk}, $J_\gamma(u)\geq J_\gamma(|u|)$, we can assume, without any loss of generality, 
that $u_n\geq 0$ a.e. in $\Omega$ for every $n\in\mathbb{N}$. 
Moreover, since $\gamma>1$ and $f>0$ a.e. in $\Omega$, we have
\[
\int_{\Omega} f(x)u_n^{1-\gamma}~dx
\leq \qform(u_n,u_n)
<\infty,
\]
which implies that $u_n>0$ a.e. in $\Omega$.
By the definition of $\lambda^1_{\logP}$ and the fact that $\lambda^1_{\logP}>0$, $\lambda^1_{\logP}\|u_n\|_{L^p(\Omega)}^p \leq \qform(u_n,u_n) \leq J_\gamma(u_n) \leq C,$ for a constant $C>0$, independent of $n$. Finally, using the definition of $\qform(\cdot,\cdot)$ and Lemma \ref{diff-F_p}, we get $\|u_n\|_{\XO} \leq c_2$, for a constant $c_2>0$, yielding $u_n \rightharpoonup u_\gamma$ in $\XO$. In view of the fact that $u_n\geq0$ and \eqref{nontriv}, it follows that $u_\gamma\not\equiv 0$ in $\Omega$ and $u_\gamma\geq0.$

We now distinguish two cases according to
$u_{n}$ belonging to $\mathcal{M}$ or $\mathcal{N}_\gamma$.

\medskip
\noindent\textbf{ Case 1.}
There exists a subsequence of $(u_{n})_{n\in\N}$ (denoted still by $u_{n}$),
which belongs to $\mathcal{N}_\gamma$.
For a fixed $\ph\in\XO$, $\ph\geq 0$ and a fixed $n$ and for every $t\geq 0$, we have
\begin{equation}
\label{g1}
\into f(x)(u_{n}+t\ph)^{1-\gamma}~dx
\leq
\into f(x)u_{n}^{1-\gamma}~dx<\infty,
\end{equation}
which ensures the existence of the corresponding positive number for the
function $u_{n}+t\ph$, denoted by $g_{n,\ph}(t)$,
so that $g_{n,\ph}(t)(u_{n}+t\ph)\in \mathcal{N}_\gamma$ due to Lemma \ref{fibermap}.
Obviously, $g_{n,\ph}(0)=1$ as $u_{n}\in \mathcal{N}_\gamma$.
For the sake of simplicity, we assume that
\[
g_{n,\ph}'(0):=
\lim_{t\to 0}
\frac{g_{n,\ph}(t)-1}{t}
\in [-\infty,+\infty].
\]
If the limit does not exist, we let $t_{k}\to 0$
(instead of $t\to 0$) with $t_{k}>0$ chosen in such a way that
\[
q_{n}:=
\lim_{k\to\infty}
\frac{g_{n,\ph}(t_{k})-1}{t_{k}}
\in [-\infty,+\infty],
\]
and replace $g_{n,\ph}'(0)$ by $q_{n}$.
We now show that 
$
|g_{n,\ph}'(0)|\leq C,
$
for a constant $C>0$ independent of $n$.
Since
$
g_{n,\ph}(t)(u_n+t\ph)\in \mathcal N,
$
we have
\[
g_{n,\ph}^{p}(t)\qform(u_n+t\ph,u_n+t\ph)
-
g_{n,\ph}^{1-\gamma}(t)
\into f(x)(u_n+t\ph)^{1-\gamma}~dx
=0.
\]
Moreover, since $u_n\in \mathcal N$,
\[
\qform(u_n,u_n)
-
\into f(x)u_n^{1-\gamma}~dx
=0.
\]
Subtracting these two relations yields
\[
\begin{split}
0
={}&
g_{n,\ph}^{p}(t)\qform(u_n+t\ph,u_n+t\ph)
-\qform(u_n,u_n)
-
g_{n,\ph}^{1-\gamma}(t)
\into f(x)(u_n+t\ph)^{1-\gamma}~dx
+
\into f(x)u_n^{1-\gamma}~dx.
\end{split}
\]
Adding and subtracting
$
\qform(u_n+t\ph,u_n+t\ph)
$
and
$
\into f(x)(u_n+t\ph)^{1-\gamma}~dx$,
we obtain

\begin{align}
\begin{split}
\label{1'}
0
={}&
\Bigl(g_{n,\ph}^{p}(t)-1\Bigr)
\qform(u_n+t\ph,u_n+t\ph)
+
\Bigl(
\qform(u_n+t\ph,u_n+t\ph)
-\qform(u_n,u_n)
\Bigr)
\\&-
\Bigl(
g_{n,\ph}^{1-\gamma}(t)-1
\Bigr)
\into f(x)(u_n+t\ph)^{1-\gamma}~dx
-
\into
f(x)
\Bigl[
(u_n+t\ph)^{1-\gamma}
-u_n^{1-\gamma}
\Bigr]~dx .
\end{split}
\end{align}
Now, we apply the mean value theorem to
$
s\mapsto s^p.
$
Since $g_{n,\ph}(0)=1$, there exists
$\xi\in (0,1)$ such that
\begin{equation}
\label{mvt-1}
g_{n,\ph}^{p}(t)-1
=
p\,\l[g_{n,\ph}(t)+\xi(g_{n,\ph}(t)-g_{n,\ph}(0))\r]^{p-1}
\Bigl(
g_{n,\ph}(t)-g_{n,\ph}(0)
\Bigr).
\end{equation}
Hence
\begin{align}
\begin{split}
\label{2}
&
\Bigl(g_{n,\ph}^{p}(t)-1\Bigr)
\qform(u_n+t\ph,u_n+t\ph)
\\
={}&
p\,\l[g_{n,\ph}(t)+\xi(g_{n,\ph}(t)-g_{n,\ph}(0))\r]^{p-1}
\Bigl(
g_{n,\ph}(t)-g_{n,\ph}(0)
\Bigr)\qform(u_n+t\ph,u_n+t\ph).
\end{split}
\end{align}
Similarly, applying the mean value theorem to
$
s\mapsto s^{1-\gamma},
$
there exists $\theta\in(0,1)$ such that
\begin{equation}\label{mvt-2}
g_{n,\ph}^{1-\gamma}(t)-1
=
(1-\gamma)
\Bigl[
g_{n,\ph}(0)
+\theta
\bigl(
g_{n,\ph}(t)-g_{n,\ph}(0)
\bigr)
\Bigr]^{-\gamma}
\Bigl(
g_{n,\ph}(t)-g_{n,\ph}(0)
\Bigr).
\end{equation}
Therefore,
\begin{align}
\begin{split}
\label{3}
\Bigl(
g_{n,\ph}^{1-\gamma}(t)-1
\Bigr)
\into f(x)(u_n+t\ph)^{1-\gamma}~dx
&=
(1-\gamma)
\Bigl[
g_{n,\ph}(0)
+\theta
\bigl(
g_{n,\ph}(t)-g_{n,\ph}(0)
\bigr)
\Bigr]^{-\gamma}\\&\qquad\times
\left(
\into
f(x)(u_n+t\ph)^{1-\gamma}~dx
\right)
\Bigl(
g_{n,\ph}(t)-g_{n,\ph}(0)
\Bigr).
\end{split}
\end{align}
Substituting \eqref{2} and \eqref{3} into \eqref{1'}, we obtain
\begin{align}
\label{4}
\begin{split}
0
=&
\Bigl\{
p\, \l[g_{n,\ph}(t)+\xi(g_{n,\ph}(t)-g_{n,\ph}(0))\r]^{p-1}
\qform(u_n+t\ph,u_n+t\ph)
\\
&\
-(1-\gamma)
\Bigl[
g_{n,\ph}(0)
+\theta
\bigl(
g_{n,\ph}(t)-g_{n,\ph}(0)
\bigr)
\Bigr]^{-\gamma}
\times
\into
f(x)(u_n+t\ph)^{1-\gamma}~dx
\Bigr\}
\Bigl(
g_{n,\ph}(t)-g_{n,\ph}(0)
\Bigr)
\\
&\ +
\Bigl(
\qform(u_n+t\ph,u_n+t\ph)
-\qform(u_n,u_n)
\Bigr)
-
\into
f(x)
\Bigl[
(u_n+t\ph)^{1-\gamma}
-u_n^{1-\gamma}
\Bigr]~dx.
\end{split}
\end{align}
Using \eqref{g1} in \eqref{4}, we obtain
\[
\begin{aligned}
0
\geq&
\Biggl\{
p\l[g_{n,\ph}(t)+\xi(g_{n,\ph}(t)-g_{n,\ph}(0))\r]^{p-1}
\qform(u_n+t\ph,u_n+t\ph)
\\
&-
(1-\gamma)
\Bigl[
g_{n,\ph}(0)
+\theta
\bigl(
g_{n,\ph}(t)-g_{n,\ph}(0)
\bigr)
\Bigr]^{-\gamma}
\times
\into
f(x)(u_n+t\ph)^{1-\gamma}~dx
\Biggr\}
\Bigl(
g_{n,\ph}(t)-g_{n,\ph}(0)
\Bigr)
\\
&\qquad+
\qform(u_n+t\ph,u_n+t\ph)
-\qform(u_n,u_n).
\end{aligned}
\]
Dividing the previous estimate by $t>0$, passing limit $t\to 0$ and using $u_{n}\in \mathcal{N}_\gamma$,
we obtain
\[
\begin{split}
0&\geq
\qform(u_{n},\ph)
+
\left[
p\qform(u_{n},u_{n})
+
(\gamma-1)\into f(x)u_{n}^{1-\gamma}~dx
\right]
g_{n,\ph}'(0)
\\&
=
\qform(u_{n},\ph)
+
(\gamma-1+p)\qform(u_{n},u_{n})g_{n,\ph}'(0).
\end{split}
\]
Using the above estimate, the fact that $\lambda^1_{\logP}>0$, the definition of $\qform(\cdot,\cdot)$, H\"older inequality and Lemma \ref{diff-F_p}, we get\[
\begin{split}
g_{n,\ph}'(0)\leq \frac{-\qform(u_n,\ph)}{(\gamma-1+p)p \qform(u_n,u_n)}
&\leq \frac{|\qform(u_n,\ph)|}{(\gamma-1+p)p \qform(u_n,u_n)}\\
&\leq \frac{\mathcal{E}_p(u_n,u_n)\mathcal{E}_p(\ph,\ph)+(b+|\rho_N|)\|u_n\|_{L^p(\Omega)}^{p-1}\|\ph\|_{L^p(\Omega)}}{(\gamma-1+p)p \lambda^1_{\logP}\|u_n\|_{L^p(\Omega)}^p}.
\end{split}
\]
Now, using the fact that $(u_{n})_{n\in\N}\subseteq \mathcal{N}_\gamma(\subseteq \mathcal{M})$ is bounded and \eqref{lpnormbddbelow}, we conclude that
\[
g_{n,\ph}'(0)\in [-\infty,+\infty),
\qquad
g_{n,\ph}'(0)\leq c_{3}
\]
uniformly in $n$ for suitable constant $c_{3}>0$.
On the other hand,
$g_{n,\ph}'(0)\neq -\infty$
and bounded uniformly from below with respect to $n$.
Indeed, by triangle inequality, \eqref{evp-ii} and the fact that $g_{n,\ph}(t)(u_n+t\ph),\, u_n \in \mathcal{N}_\gamma,$ we get
\begin{align*}
\begin{split}
&\frac1n
\left|
g_{n,\ph}(t)-1
\right| \|u_n\|_{\XO}
+
\frac1n
t g_{n,\ph}(t)  \|\varphi\|_{\XO}
\\&
\geq
\frac1n \|u_{n}-g_{n,\ph}(t)(u_{n}+t\ph)\| \geq
J_\gamma(u_{n})
-
J_\gamma(g_{n,\ph}(t)(u_{n}+t\ph))
\\&
=
\left(
\frac1p+\frac1{\gamma-1}
\right)\qform(u_{n},u_{n})
-
\left(
\frac1p+\frac1{\gamma-1}
\right)
\qform(g_{n,\ph}(t)(u_{n}+t\ph),g_{n,\ph}(t)(u_{n}+t\ph))\\
&=\left(
\frac1p+\frac1{\gamma-1}
\right)\qform(u_{n},u_{n})
-
\left(
\frac1p+\frac1{\gamma-1}
\right)
g^p_{n,\ph}(t)\qform(u_{n}+t\ph,u_{n}+t\ph),
\end{split}
\end{align*}
{\it i.e.},
\begin{align}
\label{est}
\begin{split}
&\frac1n t g_{n,\ph}(t) \|\varphi\|_{\XO}
+
\left(
\frac1p+\frac1{\gamma-1}
\right)
\left[
\qform(u_n+t\ph,u_n+t\ph)-\qform(u_n,u_n)
\right]
\\&
\geq
-
\left(
\frac1p+\frac1{\gamma-1}
\right)
(g_{n,\ph}^{p}(t)-1)
\qform(u_{n}+t\ph,u_{n}+t\ph)
-
\frac{\|u_n\|_{\XO}}{n}
\text{sgn}(g_{n,\ph}(t)-1)
\times
[g_{n,\ph}(t)-1].
\end{split}
\end{align}
Consider on the contrary that $g_{n,\ph}'(0)\to -\infty$ as $n \to \infty$. The L.H.S. of \eqref{est}, goes to $0$ as $t\to0.$
Now, dividing both sides of \eqref{est} by $t$, using \eqref{mvt-1}, first sending $t \to 0$ and then $n\to\infty$, we get a contradiction, hence $g'_{n,\ph}\neq -\infty,$ {\it i.e.},
\[
g_{n,\ph}'(0)\in (-\infty,+\infty),
\qquad
g_{n,\ph}'(0)\geq c_{4}
\]
uniformly in all large $n$,
for suitable $c_{4}\in\R$, as claimed.
Combining the above, we get
\begin{equation}\label{g'}
g_{n,\ph}'(0)\in (-\infty,+\infty),
\qquad
|g_{n,\ph}'(0)|\leq C \quad \text{for some constant } C>0,
\end{equation}
uniformly for all large $n$. 
Now, fix $\ph\in\XO$, $\ph\geq 0$ and $n \in \mathbb{N}$, by triangle inequality and \eqref{evp-ii}, we have
\[
\begin{split}
&\frac1n
\left(
|g_{n,\ph}(t)-1|\cdot \|u_n\|_{\XO}
+t g_{n,\ph}(t)\|\ph\|_{\XO}
\right) 
\geq
\frac1n
\|g_{n,\ph}(t)(u_{n}+t\ph)\|_{\XO}
\\&
\geq
J_\gamma(u_{n})
-
J_\gamma(g_{n,\ph}(t)(u_{n}+t\ph))
\\&
=
\frac1p\qform(u_n,u_n)
+
\frac1{\gamma-1}
\into f(x)u_{n}^{1-\gamma}~dx
\\&
\qquad -
\frac1p
\qform(g_{n,\ph}(t)(u_{n}+t\ph),g_{n,\ph}(t)(u_{n}+t\ph))
-
\frac{g_{n,\ph}^{1-\gamma}(t)}{\gamma-1}
\into f(x)(u_{n}+t\ph)^{1-\gamma}~dx
\\&
=
-\frac1p(g_{n,\ph}^{p}(t)-1)\qform(u_{n}+t\ph,u_{n}+t\ph)
-\frac1p
\left[\qform(u_{n}+t\ph,u_{n}+t\ph)-\qform(u_{n},u_{n})
\right]
\\
&
\qquad -
\frac1{\gamma-1}
(g_{n,\ph}^{1-\gamma}(t)-1)
\into f(x)(u_{n}+t\ph)^{1-\gamma}~dx
\\
& \qquad  -
\frac1{\gamma-1}
\left[
\into f(x)(u_{n}+t\ph)^{1-\gamma}~dx
-
\into f(x)u_{n}^{1-\gamma}~dx
\right].
\end{split}
\]
Thus, dividing by $t>0$, passing to $\liminf$ as $t\to 0$ and using \eqref{mvt-1}, \eqref{mvt-2} and \eqref{g'}, we get $f(x)u_{n}^{-\gamma}\ph \in L^1(\Omega)$ 
and
\[
\begin{split}
&\frac1n
\left(
|g_{n,\ph}'(0)|\cdot \|u_n\|_{\XO}
+\|\ph\|_{\XO}
\right)
\geq
g_{n,\ph}'(0)
\left[
-\qform(u_n,u_n)
+
\into f(x)u_{n}^{1-\gamma}~dx
\right]
-
\qform(u_n,\ph)
\\&\qquad\qquad\qquad\qquad\qquad\qquad\qquad\qquad
+
\liminf_{t\to 0}
\left[
\frac1{1-\gamma}
\into
\frac{
f(x)(u_{n}+t\ph)^{1-\gamma}
-f(x)u_{n}^{1-\gamma}
}{t}
~dx
\right]
\\&\qquad\qquad\qquad\qquad=
-
\qform(u_n,\ph)
+
\liminf_{t\to 0}
\left[
\frac1{1-\gamma}
\into
\frac{
f(x)(u_{n}+t\ph)^{1-\gamma}
-f(x)u_{n}^{1-\gamma}
}{t}
~dx
\right]
\\&\qquad\qquad\qquad\qquad\geq
-\qform(u_n,\ph)
+
\into f(x)u_{n}^{-\gamma}\ph~dx.
\end{split}
\]
Passing $n \to \infty$ in the last estimate and using Fatou's lemma, we obtain
\[
f(x)u_\gamma^{-\gamma}\ph\in L^1(\Omega)
\quad \text{and}\quad 
\qform(u_\gamma,\ph)
\geq
\liminf_{n\to\infty}
\into f(x)u_{n}^{-\gamma}\ph~dx
\geq
\into f(x)u_\gamma^{-\gamma}\ph~dx.
\] 
Thus, $u_\gamma\in \mathcal{M}$.
Now, again using Fatou's lemma and Lemma \ref{fibermap}, we have
\begin{equation*}
\begin{split}
\inf_{\mathcal{M}}J_\gamma
=
\lim_{n\to\infty}J_\gamma(u_{n})
&\geq
\liminf_{n\to\infty}
\frac{1}{p}\qform(u_n,u_n)
+
\liminf_{n\to\infty}
\left[
\frac{1}{\gamma-1}\into f(x)u_{n}^{1-\gamma}~dx
\right]
\\&
\geq
\frac1p \qform(u_\gamma,u_\gamma)
+
\frac{1}{\gamma-1}\into f(x)u_\gamma^{1-\gamma}~dx
\\&=
J_\gamma(u_\gamma)
\geq
J_\gamma(t_\gamma u_\gamma)
\geq
\inf_{\mathcal{N}_\gamma}J_\gamma
\geq
\inf_{\mathcal{M}}J_\gamma,
\end{split}
\end{equation*}
Thus, $u_\gamma\in \mathcal N_\gamma$.

\medskip
\noindent\textbf{Case 2.}
Suppose that $(u_{n})_{n\in\N}\subseteq \mathcal{M}\setminus \mathcal{N}_\gamma$ for all large $n$.
By Fatou's lemma, we get
\[\begin{split}
    \inf_{\mathcal{M}}J_\gamma
=
\lim_{n\to\infty}J_\gamma(u_{n})
&\geq
\liminf_{n\to\infty}
\frac{1}{p}\qform(u_n,u_n)
+
\liminf_{n\to\infty}
\left[
\frac{1}{\gamma-1}\into f(x)u_{n}^{1-\gamma}~dx
\right]
\\&
\geq
\frac1p \qform(u_\gamma,u_\gamma)
+
\frac{1}{\gamma-1}\into f(x)u_\gamma^{1-\gamma}~dx
\\&=
J_\gamma(u_\gamma)
\geq
J_\gamma(t_\gamma u_\gamma)
\geq
\inf_{\mathcal{N}_\gamma}J_\gamma
\geq
\inf_{\mathcal{M}}J_\gamma.
\end{split}\]
Thus, all the above inequalities turn into equalities and we get
$ t_\gamma=1, \
u_\gamma\in \mathcal{N}_\gamma
$
and $u_\gamma$ is a minimizer of energy on $\mathcal{N}_\gamma$. 
Now, fix $\ph\in\XO,\ \ph\geq0,\ \ph\not\equiv 0.$ 
Since $u_\gamma$ is a minimizer of $J_\gamma$, for sufficiently small $\varepsilon>0$, we have
\[\begin{split}
0&\leq
\frac{J_\gamma(u_\gamma+\varepsilon \ph)-J_\gamma(u_\gamma)}{\varepsilon}=\frac{\l(\qform(u_\gamma+\eps \ph, u_\gamma+\eps \ph)-\qform(u_\gamma,u_\gamma)\r)}{p\eps}\\&\qquad\qquad\qquad\qquad\quad+\frac{1}{\eps(\gamma-1)}\l(\into f(x)\l[u_\gamma+\eps\ph\r]^{1-\gamma}~dx-\into f(x)\l[u_\gamma\r]^{1-\gamma}~dx\r),
\end{split}\]
{\it i.e.,}
\begin{align}\label{estimate1}\begin{split}
\frac{-1}{\eps(\gamma-1)}\Bigg(
&\into f(x)\l[u_\gamma+\eps\ph\r]^{1-\gamma}~dx-\into f(x)\l[u_\gamma\r]^{1-\gamma}~dx
\Bigg)\\
& \qquad \leq
\frac{\l(
\qform(u_\gamma+\eps\ph,
u_\gamma+\eps\ph)
-\qform(u_\gamma,
u_\gamma)
\r)}{p\eps}.\end{split}
\end{align}
Using the fact that $t\mapsto t^{1-\gamma}$, $\gamma>1$ is a decreasing function, by Fatou's lemma, it is easy to see that
\[\into f(x)u_\gamma^{-\gamma}\ph ~dx\leq \lim_{\eps\to 0} \l[\frac{-1}{\eps(\gamma-1)}\Bigg(
\into f(x)\l[u_\gamma+\eps\ph\r]^{1-\gamma}~dx-\into f(x)\l[u_\gamma\r]^{1-\gamma}~dx\bigg)\r]. \]
Passing $\eps\to 0$ in \eqref{estimate1} and using the above estimate, we get
\[\qform(u_\gamma,\ph)
-\int_{\Omega}f(x)u_\gamma^{-\gamma}\ph~dx
\geq 0.\]
We thus conclude that in either case,
$
u_\gamma\in \mathcal{N}_\gamma
$
and
\[
\qform(u_\gamma,\ph)
-
\into f(x)u_\gamma^{-\gamma}\ph~dx
\geq 0
\ \ 
\text{for every } 0\leq\ph\in\XO, \ \ph\not\equiv 0.
\] 
\end{proof}
\medskip
\noindent \textbf{\textit{Proof of Theorem \ref{exist>1}:}}
By Lemma \ref{lem:Nc_props} and Lemma \ref{lem:minimizing_seq}, there exists a nonnegative minimizer $u_\gamma \in \mathcal{N}_\gamma$ for $J_\gamma$ on $\mathcal{M}$. Moreover, we have
\[
\int_{\Omega} f(x) u_\gamma^{1-\gamma}~dx
\leq \qform(u_\gamma,u_\gamma)
<\infty,
\]
 since $\gamma>1$, the above estimate with reverse H\"older inequality directly implies that $u_\gamma>0$ a.e. in $\Omega$.
Repeating the same arguments as in the proof of  Theorem \ref{exist<1}, we conclude that $u_\gamma\in\XO$ is a weak solution to \eqref{main_problem-1}.
\qed\\
\subsection{Uniqueness results}
In this subsection, we first prove the following weak comparison principle.
\begin{proposition}
\label{comparison-principle}
Let $\Omega\subseteq\mathbb{R}^N$ be a bounded open set,
$p>1$ and $\gamma>0$. Let $(h_\Omega(x)+\rho_N)\geq 0,$ for every $x\in\Omega$, where $h_\Omega,\, \rho_N$ are defined in \eqref{h-def}, \eqref{rho-N-def}, respectively. Let $f \geq 0$ a.e. in $\Omega$, $u,v\in \XO$ are positive
a.e. in $\Omega$ and satisfy
\begin{equation}\label{sub-superinequ}
\qform(u,\ph) \leq \into fu^{-\gamma}\ph~dx \quad \text{and} \quad 
\qform(v,\ph) \geq \into fv^{-\gamma}\ph~dx,
\end{equation}
for every $\ph\in \XO$ and $u=0=v\text{ in }\R^N\setminus\Omega$. Then,
$
u\leq v
\ \text{a.e. in }\Omega.
$
\end{proposition}

\begin{proof}Let
$
w:=(u-v)^+.
$
Using $w$ as a test function in \eqref{sub-superinequ}, we obtain
\[
\qform(u,w)
\leq
\into  f u^{-\gamma}w~dx \quad \text{and}\quad \qform(v,w)
\geq
\into  f v^{-\gamma}w~dx.
\]
Subtracting the latter inequality from the former gives
\begin{align}
&\qform(u,w)-\qform(v,w)\leq
\into 
f(x) \left(u^{-\gamma}-v^{-\gamma}\right)w~dx.
\label{eq:comparison}
\end{align}
Since $\gamma>0$, the function
$t\mapsto t^{-\gamma}$ is strictly decreasing on
$(0,\infty)$ and $f(x) \geq 0$ a.e. in $\Omega$, we have
\[
\into 
f(x) \left(u^{-\gamma}-v^{-\gamma}\right)w~dx
\leq 0.
\]
On the other hand, using \eqref{omega-rep-operator}, the fact that $(h_\Omega(x)+\rho_N)\geq 0$ for $x\in\Omega$ and the monotonicity of the map $t \mapsto |t|^{p-2}t\ (t>0, \ p>1$), we get
\begin{align*}
\qform(u,w)-\qform(v,w)\geq 0.
\end{align*}
Combining this inequality with \eqref{eq:comparison},
we obtain
\[
\qform(u,w)-\qform(v,w)= 0
\]
Consequently, by \eqref{omega-rep-operator} and the fact that $(h_\Omega(x)+\rho_N)\geq 0$, for every $x\in\Omega,$ we get that $w=0$ a.e. in $\Omega$. Hence,
$
u\leq v$ a.e. in $\Omega.$
\end{proof}

\medskip
\noindent \textbf{\textit{Proof of Theorem \ref{uniqueness}:}}
Suppose that $u_1,u_2$ are two distinct weak solutions to \eqref{main_problem-1}. Using Proposition \ref{comparison-principle}, we get $u_1\leq u_2$ and $u_2\leq u_1$, which in turn implies $u_1=u_2$ and this finishes the proof. 

\begin{remark}
When $p=2$, the condition $h_\Omega(x)+\rho_N \geq 0$ for every $x\in\Omega$ is not necessary to establish uniqueness of solutions. Indeed,
we choose the test function $w=(u-v)^+$ and write
\[
\psi=u-v=(u-v)^+-(u-v)^-,
\qquad
w=(u-v)^+=\psi^+.
\]
We evaluate the following expressions:
\[
\begin{aligned}
[\psi(x)-\psi(y)][w(x)-w(y)]
&=[\psi^+(x)-\psi^-(x)-\psi^+(y)+\psi^-(y)]
  [\psi^+(x)-\psi^+(y)]\\
&=[\psi^+(x)-\psi^+(y)]^2
  +\psi^-(y)\psi^+(x)+\psi^-(x)\psi^+(y)\geq0,
\end{aligned}
\] 
and
\[\psi(x)w(y)=\psi^+(x)\psi^+(y)-\psi^-(x)\psi^+(y)\leq \psi^+(x)\psi^+(y) \, 
\text{ and } \,
\psi(x)w(x)=\l[\psi^+(x)\r]^2,\]
where we have used $\psi^-(x)\psi^+(x)=0$ and
$\psi^-(y)\psi^+(y)=0$. 
Using these and the definition of $\mathcal{E}_{\mathcal{L}_2}(\cdot,\cdot),$ we get
\[
\begin{split}
\mathcal{E}_{\mathcal{L}_2}(u,w)-\mathcal{E}_{\mathcal{L}_2}(v,w)&\geq \frac{C_{N,2}}{2}\inta \frac{[\psi^+(x)-\psi^+(y)]^2}{|x-y|^N} ~dy ~dx-C_{N,2} \intb \frac{\psi^+(x)\psi^+(y)}{|x-y|^N} ~dy ~dx\\&\qquad\qquad+\rho_N \into \l[\psi^+(x)\r]^2 ~dx= \mathcal{E}_{\mathcal{L}_2}(\psi^+,\psi^+)\geq \lambda^1_{\mathcal{L}_2}\|\psi^+\|_{L^2(\Omega)}^2\geq 0. \end{split}\]
Now, repeating the arguments of Proposition \ref{comparison-principle} and the proof of Theorem \ref{uniqueness}, we get the required result even without the restrictive condition $h_\Omega(x)+\rho_N\geq 0$ for every $x\in\Omega.$

\end{remark}

\appendix
\section{}
\label{appendix}

\setcounter{theorem}{0}
\renewcommand{\thetheorem}{A.\arabic{theorem}}

Here, we recall some known inequalities and results from the literature and prove some preliminary results.


\begin{lemma}\label{elemen-2}
\cite[Lemma 2.1]{Dyda-Jarohs-Sk}
For all $a,b \in \mathbb{R},$ the following estimates hold: if $p \in (1,2]$, then
\[
|h(a+b)-h(a)|
\leq
\left(3^{p-1}+2^{p-1}\right)|b|^{p-1}
\]
and if $p \geq 2$, then
\[
|h(a+b)-h(a)|
\leq
(p-1)|b|\bigl(|a|+|b|\bigr)^{p-2}.
\]
\end{lemma}

\begin{proposition}
\cite[Corollary 6.3]{Foghem}
\label{cpct-embed}
Let $p\in(1,\infty)$ and $\Omega\subseteq\R^N$ be bounded and open. Then, the embedding
\[
\XO\hookrightarrow L^p(\Omega)
\]
is compact.
\end{proposition}


\begin{lemma}\cite[Lemma 3.3]{Arora-Giacomoni-Hajaiej-Vaishnavi}
\label{diff-F_p}
    Let $\Omega\subseteq\R^N$ be an open, bounded set and $u, v \in L^p(\Omega)$ such that $u=0=v$ in $\mathbb{R}^N \setminus \Omega.$ Then, the map $(u,v) \mapsto \mathcal{F}_p(u,v)$ is well defined and 
    \[
    |\mathcal{F}_p(u,v)| \leq a \l(\|u\|_{L^{p-1}(\Omega)}^{p-1} \|v\|_{L^1(\Omega)} + |\Omega| \|v\|_{L^p(\Omega)} \|u\|_{L^p(\Omega)}^{p-1}\r) \leq b\|u\|_{L^p(\Omega)}^{p-1}\|v\|_{L^p(\Omega)},
    \]
    where $a, b$ are constants depending on $N, \ p.$
\end{lemma}


\begin{lemma}
\label{min-lemma}
Let $p>1$, $0<\gamma\leq 1$ and $c_1,c_2,c_3>0$. Define
\[
h_1(t)=-c_1t^{1-\gamma}+c_2t^p,
\qquad
h_2(t)=-c_3t+c_2t^p
\qquad t>0.
\]
Then, the following are true:\begin{enumerate}\item[\textnormal{(i)}]$h_1$ and $h_2$ are bounded below on $(0,\infty)$ and have finite infima.
\item[\textnormal{(ii)}]
\[
h_1(t)\geq \frac{c_2}{2}t^p-C_2,
\qquad
h_2(t)\geq \frac{c_2}{2}t^p-C_4,
\]
where
\[
C_2=
\begin{cases}
\displaystyle
\frac{(p+\gamma-1)c_1}{p}
\left(
\frac{2c_1(1-\gamma)}{c_2p}
\right)^{\frac{1-\gamma}{p+\gamma-1}},
& 0<\gamma<1,\\[1.2em]
c_1, & \gamma=1.
\end{cases}
\quad\text{and} \quad
C_4=
\frac{(p-1)c_3}{p}
\left(
\frac{2c_3}{c_2p}
\right)^{\frac{1}{p-1}}.
\]
\end{enumerate}
\end{lemma}

\begin{proof}
Since $0<\gamma\leq 1$ and $p>1$, we have
$0\leq 1-\gamma<p$. Both $h_1$ and $h_2$ are continuous
on $(0,\infty)$ and satisfy
\[
\lim_{t\to\infty}h_i(t)=\infty,
\qquad i=1,2.
\]
Moreover, as $t\to0^+$,
\[
\lim_{t\to0^+}h_1(t)=
\begin{cases}
0, & 0<\gamma<1,\\
-c_1, & \gamma=1,
\end{cases}
\qquad
\lim_{t\to0^+}h_2(t)=0.
\]
Consequently, both functions are bounded below on $(0,\infty)$
and have finite infima.
Next, consider
\[
h_1(t)-\frac{c_2}{2}t^p
=-c_1t^{1-\gamma}+\frac{c_2}{2}t^p.
\]
For $0<\gamma<1$, this function attains its global minimum
at
\[
t_1=
\left(
\frac{2c_1(1-\gamma)}{c_2p}
\right)^{\frac{1}{p+\gamma-1}},
\]
and its minimum value is $-C_2$, where
$
C_2=
\frac{(p+\gamma-1)c_1}{p}
\left(
\frac{2c_1(1-\gamma)}{c_2p}
\right)^{\frac{1-\gamma}{p+\gamma-1}}.
$
Thus,
$
h_1(t)\geq \frac{c_2}{2}t^p-C_2.
$
When $\gamma=1$, we have
\[
h_1(t)-\frac{c_2}{2}t^p
=-c_1+\frac{c_2}{2}t^p\geq -c_1.
\]
Hence the same inequality holds with $C_2=c_1$.
Similarly,
\[
h_2(t)-\frac{c_2}{2}t^p
=-c_3t+\frac{c_2}{2}t^p
\]
attains its global minimum at
$
t_2=
\left(
\frac{2c_3}{c_2p}
\right)^{\frac{1}{p-1}}
$
with minimum value $-C_4$, where
$
C_4=
\frac{(p-1)c_3}{p}
\left(
\frac{2c_3}{c_2p}
\right)^{\frac{1}{p-1}}.
$
Therefore,
\[
h_2(t)\geq \frac{c_2}{2}t^p-C_4.
\]
This completes the proof.
\end{proof}

\section*{Acknowledgement}
The authors would like to thank Sven Jarohs for bringing the work
\cite{Jarohs-Saldana-Weth} to their attention and for a helpful
discussion on the relative density condition.

The first author gratefully acknowledges the financial support of the Anusandhan National Research Foundation (ANRF), India, under Grant No. ANRF/ARGM/2025/000272/MTR. The second author is supported by the UGC Senior Research Fellowship (Reference No. 221610015405).

\section*{Declaration of AI Use}
During the preparation of this work, the authors used ChatGPT and Gemini solely to improve the grammar, language flow and readability. All mathematical results and proofs were developed and checked independently, by the authors.

\end{document}